\documentclass[11pt]{article}
\usepackage[T1]{fontenc}
\usepackage{lmodern,amsmath,amssymb,amsthm,mathrsfs,mathtools,booktabs,microtype}
\usepackage[margin=1in]{geometry}
\usepackage{xcolor,tikz,longtable,array}
\usepackage[colorlinks=true,linkcolor=blue!45!black,citecolor=blue!45!black,urlcolor=blue!45!black,bookmarksnumbered=true,hypertexnames=false]{hyperref}
\newtheorem{theorem}{Theorem}[section]
\newtheorem{proposition}[theorem]{Proposition}
\newtheorem{lemma}[theorem]{Lemma}
\newtheorem{corollary}[theorem]{Corollary}
\theoremstyle{definition}
\newtheorem{definition}[theorem]{Definition}

\theoremstyle{plain}
\newtheorem{remark}[theorem]{Remark}
\newcommand{\OO}{\mathcal O}
\newcommand{\pp}{\mathfrak p}
\newcommand{\A}{\mathfrak A}
\newcommand{\PP}{\mathfrak P}
\newcommand{\Bld}{\mathcal B}
\newcommand{\VV}{\mathscr V}

\newcommand{\GL}{\operatorname{GL}}
\newcommand{\Ar}{\operatorname{Ar}}
\newcommand{\Ind}{\operatorname{Ind}}
\newcommand{\cInd}{\operatorname{c-Ind}}
\newcommand{\Hom}{\operatorname{Hom}}
\newcommand{\End}{\operatorname{End}}
\newcommand{\Fix}{\operatorname{Fix}}
\newcommand{\Nrd}{\operatorname{Nrd}}
\newcommand{\Trd}{\operatorname{Trd}}
\newcommand{\Tr}{\operatorname{Tr}}

\newcommand{\bJ}{\boldsymbol J}
\newcommand{\Irr}{\operatorname{Irr}}
\newcommand{\rad}{\operatorname{rad}}

\newcommand{\scl}{\mathfrak s}
\newcommand{\Fp}{\mathbf F_p}

\title{Geometric Classification of Types for Supercuspidal Representations of Inner Forms of $\GL_N$}
\author{Jiaqi Xie}
\date{}
\hypersetup{pdftitle={Geometric Classification of Types for Supercuspidal Representations of Inner Forms of GL\_N},pdfsubject={Geometric classification of supercuspidal archetypes of inner forms of GL\_N}}
\begin{document}
\maketitle
\begin{abstract}
Let $G=\GL_N(D)$, where $D$ is a central division algebra over a
nonarchimedean local field $F$. For positive-depth supercuspidal
representations of $G$ associated with separable maximal parameter
fields and satisfying suitable hypotheses on their defining
simple-type data, we establish a geometric classification of their
archetypes in terms of orbits of stable vertices in the Bruhat--Tits
building. The contributing orbits are characterized by a coisotropic
condition arising from the finite symplectic structure associated
with the simple character, yielding a natural bijection with the
full set of archetypes. We also prove that an archetype is unique
whenever the ramification index of the maximal parameter field is
coprime to $N$. Finally, an explicit tame example for $\GL_3(D)$
within the range of the classification theorem has exactly four
archetypes and disproves two conjectures of Latham and Nevins
concerning maximal-compact types.
\end{abstract}
\clearpage
\tableofcontents
\clearpage

\section{Introduction}\label{unified:sec:intro}

\subsection{Background and motivation}

The theory of types provides an approach to the smooth representation
theory of reductive $p$-adic groups through representations of compact
open subgroups. Bushnell and Kutzko constructed simple types for
$\GL_N(F)$~\cite{BK93} and developed a framework for Bernstein
components in general reductive groups~\cite{BK98}. Moy and Prasad's
unrefined minimal $K$-types~\cite{MP94} and Morris's level-zero
types~\cite{Morris99} provide further foundations for the study of
compact types and the Bruhat--Tits building.

A central question is the unicity of maximal-compact types within a
fixed supercuspidal inertial class. Henniart treated $\GL_2$ in an
appendix to Breuil--M\'ezard~\cite{Henniart02}, and Pa\v{s}k\={u}nas
established the unicity and multiplicity-one result for supercuspidal
representations of $\GL_N(F)$~\cite{Paskunas}. To formulate the
unicity problem in terms of $G$-conjugacy, Latham introduced the notion
of an \emph{archetype} in his study of $\mathrm{SL}_2(F)$~\cite{Latham16}.
He subsequently established unicity for depth-zero supercuspidals of
arbitrary reductive $p$-adic groups~\cite{Latham17}. Latham also
classified the archetypes of essentially tame supercuspidals of
$\mathrm{SL}_N(F)$, with applications to inertial Langlands
correspondence~\cite{Latham18}. Work of Nadimpalli on typical
representations for non-supercuspidal Bernstein components provides
related results in the split general linear setting
\cite{Nadimpalli17,Nadimpalli19}.

For inner forms $\GL_N(D)$, S\'echerre constructed simple characters
\cite{Secherre}, while S\'echerre and Stevens established maximal
simple types for positive-level supercuspidal representations and
studied their intertwining and conjugacy~\cite{SSIV,SSVI}.
Mayeux and Yamamoto compared these constructions with Yu's
tame-supercuspidal construction in the relevant setting~\cite{MY}.
Yamamoto proved unicity of archetypes under an unramifiedness
hypothesis on the defining simple stratum, without requiring the
parameter field to be maximal, and exhibited the failure of unicity
without this assumption~\cite{Yamamoto22}. Within the
maximal-parameter-field setting considered here, we extend the
ramification range of the unicity result by replacing
$e(L/F)=1$ with the weaker coprimality condition below. Latham and
Nevins investigated unicity for toral supercuspidals
\cite{LathamNevins19} and used fixed-point geometry in Bruhat--Tits
buildings to detect atypical Mackey components~\cite{LathamNevins}.
Their conjectures on the relation between archetypes and the compact
types from which they arise provide further motivation for the present
work.

Recall that, for a supercuspidal inertial class $\mathfrak s=[G,\pi]_G$,
an $\mathfrak s$-\emph{type} is a pair $(J',\lambda')$, with $J'$
compact open and $\lambda'$ an irreducible smooth representation of
$J'$, such that for every irreducible smooth $G$-representation $\Pi$,
\[
 \Hom_{J'}(\lambda',\Pi)\ne0
 \quad\Longleftrightarrow\quad \Pi\in\mathfrak s.
\]
An \emph{archetype} for $\mathfrak s$ is the $G$-conjugacy class
$[K,\rho]_G$ of an $\mathfrak s$-type with $K$ a maximal compact
subgroup. We write $\Ar(\pi)$ for the set of archetypes of $\pi$.
The aim of this paper is to classify the full set $\Ar(\pi)$ for a
large class of positive-depth supercuspidal representations of inner
forms of general linear groups, rather than to address only the
unicity question.

\subsection{Main results}

Let $F$ be a nonarchimedean local field with residue field $k_F$ of
cardinality $q_F$ and residual characteristic $p$. Let $D/F$ be a
central division algebra of index $d$, put $A=M_N(D)$ and
$G=A^\times=\GL_N(D)$, and assume $Nd>1$. We work with smooth complex
representations and the reduced Bruhat--Tits building of $G$. At a
vertex $y=[\Lambda_y]$, let
\[
 K_y=\operatorname{Aut}_{\OO_D}(\Lambda_y)
\]
be the corresponding maximal compact subgroup.

Fix a separable maximal subfield $L\subset A$, with $[L:F]=Nd$,
and an $L$-pure hereditary order $\A$ in $A$, so that $L^\times$
normalizes $\A$. Let $[\A,n,0,\beta]$ be a positive-level simple
stratum with $F[\beta]=L$. For this stratum, write
\[
 H=H^1(\beta,\A),\qquad
 J^1=J^1(\beta,\A),\qquad J=J(\beta,\A).
\]
Fix an associated maximal simple type $(J,\lambda)$. Choose an
extension $\Lambda$ of $\lambda$ to $\bJ=L^\times J$, and set
\[
 \pi=\cInd_{\bJ}^G\Lambda.
\]

Since $\OO_L^\times\subseteq J$, a vertex is fixed by
$\OO_L^\times$ precisely when its lattice is $\OO_L$-stable. We
therefore consider the set of stable vertices and its field-orbit set
\[
 \mathscr V_L=\{y=[\Lambda_y]:\OO_L\Lambda_y\subseteq\Lambda_y\},
 \qquad
 \mathscr S_L=L^\times\backslash\mathscr V_L.
\]
The corresponding maximal compact subgroups $K_y$ are natural
candidates to support archetypes. Our main classification theorem
will show that, under its hypotheses, a stable vertex contributes
an archetype precisely when the associated subspace in a finite
symplectic space is coisotropic.

The stable-orbit set also has an arithmetic interpretation. A vertex
$[\Lambda]$ is $\OO_L$-stable exactly when its maximal endomorphism
order contains $\OO_L$. Consequently, the $L^\times$-orbits of stable
vertices are naturally identified with
$\mathcal N_0$-conjugacy classes of integral embeddings of
$\OO_L$ into a fixed maximal order. More explicitly, put
$\mathfrak M_0=M_N(\OO_D)$ and
$\mathcal N_0=N_G(\mathfrak M_0)$. There is a natural bijection
\[
 \mathscr S_L\simeq
 \mathcal N_0\backslash
 \operatorname{Emb}_{\OO_F}(\OO_L,\mathfrak M_0).
\]
If
$\gamma\in\OO_L$ satisfies $\OO_F[\gamma]=\OO_L$ and has minimal
polynomial $P_\gamma\in\OO_F[X]$, then the embedding-orbit set also has the characteristic-polynomial
realization
\[
 \mathscr S_L\simeq
 \mathcal N_0\backslash\mathcal X_{P_\gamma}(\mathfrak M_0),
 \qquad
 \mathcal X_{P_\gamma}(\mathfrak M_0)
 =\{a\in\mathfrak M_0:
       \operatorname{ch}^{\mathrm{red}}_a=P_\gamma\}.
\]
This is the integral-orbit dictionary proved in
Proposition~\ref{HD:prop:hd-integral-orbit-dictionary}. The arithmetic
context is related to work on integral embeddings and integral
conjugacy orbits in central simple algebras; see Xie and
Xu~\cite{XieXu26} and Xie~\cite{Xie25}. The auxiliary generator
$\gamma$ need not coincide with the simple-stratum parameter $\beta$.

Set
\[
 q=-k_0(\beta,\A)>0,\qquad
 t=v_{\A}(\tau_L)>0,\qquad q_0=q/t=-k_F(\beta),
\]
where $\tau_L$ is a uniformizer of $L$. The realization formula
gives $q_0\in\mathbf Z_{>0}$. Our geometric classification uses the
following uniform containment hypothesis:
\begin{equation}\label{unified:H}
 \tag{H} H\subseteq K_y\quad\text{for every }y\in\mathscr V_L.
\end{equation}
Let $\theta$ be the simple character of $H$ occurring in
$\lambda|_H$. The nondegenerate commutator pairing associated with
$\theta$ endows
\[
 \mathsf V=J^1/H
\]
with the structure of a finite symplectic $\mathbb F_p$-vector
space (see S\'echerre~\cite[Th\'eor\`eme~3.52]{Secherre} and
Section~\ref{CL:sec:heisenberg-local} below). Whenever
$H\subseteq K_y$, put
\[
 W_y=(J^1\cap K_y)/H\subseteq\mathsf V,
 \qquad
 \mathscr Y_\theta=
 \{y\in\mathscr V_L:W_y^\perp\subseteq W_y\}.
\]
Also set
\[
 U=J^{\lceil q/2\rceil}(\beta,\A),
 \qquad
 M_y=\Ind_{J\cap K_y}^{K_y}
       (\lambda|_{J\cap K_y}).
\]
Our first main result gives a complete geometric classification of
the archetypes of $\pi$.

\begin{theorem}\label{CL:thm:general-full-classification}
Assume (H) and $q_0\ge2$. Then there is a natural bijection
\begin{equation}\label{CL:eq:general-full-bijection}
 L^\times\backslash
 \{y\in\mathscr V_L:W_y^\perp\subseteq W_y\}
 \xrightarrow{\ \sim\ }\Ar(\pi).
\end{equation}
Each contributing original component has a unique typical
irreducible constituent of multiplicity one. Moreover,
\begin{equation}\label{CL:eq:typical-support}
 \{y:M_y\text{ contains a typical constituent}\}
  =U\mathscr Y_\theta.
\end{equation}
Every $U$-orbit in this support contains exactly one stable vertex.
In particular, all stable orbits contribute if and only if every
$W_y$ is coisotropic.
\end{theorem}

Thus the coisotropic condition determines exactly which stable-field
orbits contribute, while the exhaustion of Mackey components in the
proof shows that no additional archetypes occur outside this
geometric parametrization.

A useful special case occurs under the stronger containment
condition
\begin{equation}\label{unified:C}
 \tag{C} J\subseteq K_y\quad\text{for every }y\in\mathscr V_L.
\end{equation}
If (C) holds and $q_0\ge2$, every stable vertex contributes, and
Corollary~\ref{CL:cor:contained-case} identifies $\mathscr S_L$
with $\Ar(\pi)$. We also prove independence of the type presentation
in this contained range; see Proposition~\ref{HD:thm:hd-canonical-type-comparison}.

Our second main result gives a sufficient arithmetic condition for
unicity. Yamamoto~\cite{Yamamoto22} proved unicity under an
unramifiedness hypothesis on the defining simple stratum. We extend
this in the ramification direction by replacing the condition
$e(L/F)=1$ with the weaker coprimality condition below.

\begin{theorem}\label{CL:thm:coprime-unicity}
Let $\pi$ be a positive-level irreducible supercuspidal
representation of $G=\GL_N(D)$ containing a maximal simple type
$(J,\lambda)$ associated with a simple stratum
$[\A,n,0,\beta]$. Assume that $L=F[\beta]$ is separable and maximal
in $A=M_N(D)$. If
\[
 \gcd(e(L/F),N)=1,
\]
then $\pi$ admits exactly one archetype. More precisely, the set
$\mathscr V_L$ consists of one vertex $x$, the group $J$ is
contained in $K_x$, and
\[
 \Ar(\pi)=\{[K_x,\Ind_J^{K_x}\lambda]_G\}.
\]
\end{theorem}

Finally, we disprove Conjectures~6.1 and~6.3 of
Latham--Nevins~\cite{LathamNevins} with a tame maximal field
$L\subset M_3(D)$, where $D/F$ has index three and
$e(L/F)=f(L/F)=3$. The associated minimal simple stratum has
$q_0=2$ and satisfies the uniform containment hypothesis (H),
so Theorem~\ref{CL:thm:general-full-classification} applies.
The ten stable vertices form four contributing $L^\times$-orbits,
giving exactly four archetypes. One of them occurs in an original
Mackey component at a vertex $y$ where $J\not\subseteq K_y$.
We realize $(J,\lambda)$ as the original compact type of a
cuspidal Yu datum and show that this archetype does not arise
from any contained conjugate of that type. Thus both conjectures fail.

\subsection{Organization}

Section~2 establishes the integral-orbit dictionary and develops the
geometry and coordinates of $\OO_L$-stable vertices. Section~3
collects the required simple-type, intertwining, and building tools.
Section~4 proves the coisotropic classification, its contained-case
consequence, the independence of type presentation in the contained
range, and the coprime-ramification unicity theorem. Section~5 gives
the counterexample to the Latham--Nevins conjectures.

\section{Orbits and lattices}

In this section, we describe the geometry of $\OO_L$-stable
vertices in the Bruhat--Tits building of $G$. The link with
integral embeddings into maximal orders gives an arithmetic
interpretation of their $L^\times$-orbits. We then give lattice
coordinates and orbit counts used in the classification developed
in Section~\ref{CL:sec:local}.

\subsection{Building geometry and maximal compact subgroups}
\label{HD:sec:geometry}

We use the lattice realization of the reduced building, as in
\cite[Section 2]{Skod}. Throughout this section we realize
$A=\End_D(V)$ with $V=D^N$ as a right $D$-vector space, and put
$T_0=\OO_L^\times$. A vertex is a class $[\Lambda]$ of right
$\OO_D$-lattices, where
\[
 [\Lambda]=[\Lambda']
 \quad\Longleftrightarrow\quad
 \Lambda'=\Lambda\varpi_D^m\quad\text{for some }m\in\mathbf Z.
\]
Here $\varpi_D$ is a uniformizer of $D$.  Right multiplication of
a lattice in this formula is not being identified with a central
element of $G$.  Set
\[
 \Lambda_0=\OO_D^N,\qquad y_0=[\Lambda_0],\qquad
 \mathfrak M_0=M_N(\OO_D),\qquad K_0=\GL_N(\OO_D),
 \qquad \nu(g)=v_F(\Nrd_{A/F}(g)).
\]
Here $\Nrd_{A/F}$ denotes the reduced norm of the central simple
$F$-algebra $A$, see \cite[Chap.~VIII, \S~17]{BourbakiAlgVIII}.

\begin{lemma}\label{HD:lem:hd-precise-normalizer}
Let $t_D=\varpi_DI_N$, acting on column vectors by left
multiplication.  Then
\begin{align*}
 \mathcal N_0:=N_G(\mathfrak M_0)
 &=\operatorname{Stab}_G(y_0)=N_G(K_0)
   =K_0\rtimes\langle t_D\rangle,\\
 K_0&=\mathcal N_0\cap\ker\nu.
\end{align*}
The lattice-shift homomorphism and its norm description are
\[
 \mathcal N_0/K_0\xrightarrow{\ \sim\ }\mathbf Z,
 \qquad g\Lambda_0=\Lambda_0\varpi_D^m
       \longmapsto m=\nu(g)/N.
\]
Moreover
\[
 \mathcal N_0/(F^\times K_0)\simeq\mathbf Z/d\mathbf Z.
\]
The group $K_0$ is maximal compact and has $y_0$ as its unique fixed
vertex.  All maximal compact subgroups are its $G$-conjugates.
For $y=g y_0$, the corresponding statements hold with
\[
 \mathfrak M_y=g\mathfrak M_0g^{-1},\qquad
 K_y=gK_0g^{-1},\qquad
 \widetilde K_y=g\mathcal N_0g^{-1}.
\]
In particular $K_y$ is the maximal compact subgroup at $y$, whereas
$\widetilde K_y$ is the full vertex stabilizer.
\end{lemma}

\begin{proof}
These are standard consequences of the lattice-chain description of
$\GL_N(D)$ and its reduced building, see
\cite[Section~1.2]{SSIV} and \cite[Section~2]{Skod}.
For the standard one-step lattice chain, the unit subgroup is $K_0$,
and $t_D$ shifts the chain by one step.  The norm valuation satisfies
$\nu(t_D)=N$, whereas a central scalar $a\in F^\times$ has lattice
shift $d\,v_F(a)$.  Hence
$\mathcal N_0/(F^\times K_0)\simeq\mathbf Z/d\mathbf Z$.
\end{proof}

For an $\OO_L$-stable vertex $y$, choose a right $\OO_D$-lattice
$\Lambda_y$ representing it and put
\[
 \mathfrak B_y=\End_{\OO_D}(\Lambda_y),\qquad
 \mathfrak R_y=\rad\mathfrak B_y,\qquad
 K_y=\mathfrak B_y^\times,\qquad K_y^+=1+\mathfrak R_y.
\]
Note that these objects depend only on the vertex $y$, not on the choice of representative lattice $\Lambda_y$.

We next establish finiteness of the stable-vertex set. This
implies that the orbit sets considered below are finite.

\begin{lemma}\label{HD:hd:finite-search}
The set $\VV(\OO_L)$ is nonempty and finite.
More explicitly, there are an $\OO_L$-lattice $M_0\subset V$
and an integer $m\ge0$ such that every $L^\times$-orbit of
$\OO_L$-stable right $\OO_D$-lattices contains a representative
$\Lambda$ satisfying
\begin{equation}\label{HD:hd:lattice-sandwich}
 \mathfrak p_L^mM_0\subset\Lambda\subset M_0.
\end{equation}
\end{lemma}

\begin{proof}
The commuting left $L$-action and right $D$-action give
\[
 L\otimes_FD^{\mathrm{op}}
       \simeq\End_L(V)\simeq M_d(L),
 \qquad \dim_LV=d.
\]
Indeed the source is a central simple $L$-algebra, its action
is nonzero and hence faithful, and the two sides have the
same $L$-dimension.
Let $S$ be the image of
$\OO_L\otimes_{\OO_F}\OO_D^{\mathrm{op}}$.
It is a full $\OO_L$-order in $\End_L(V)$.
If $M$ is any full $\OO_L$-lattice in $V$, then $M_0=SM$
is a full $S$-stable $\OO_L$-lattice. In particular it is
also a right $\OO_D$-lattice, so stable vertices exist.
Fullness of $S$ gives an integer $m\ge0$ with
\begin{equation}\label{HD:hd:order-conductor}
 \mathfrak p_L^m\End_{\OO_L}(M_0)
       \subset S\subset\End_{\OO_L}(M_0).
\end{equation}

Every stable right $\OO_D$-lattice is an $S$-stable
$\OO_L$-lattice. Scale one by a power of a uniformizer of $L$
so that $\Lambda\subset M_0$ but
$\Lambda\not\subset\mathfrak p_LM_0$.
There is then a primitive vector $v\in\Lambda$.
Since $\End_{\OO_L}(M_0)v=M_0$, equation
\eqref{HD:hd:order-conductor} gives
\[
 \mathfrak p_L^mM_0\subset Sv\subset\Lambda\subset M_0.
\]
There are only finitely many submodules of the finite
additive group $M_0/\mathfrak p_L^mM_0$.
The submodules stable under the image of $S$ give all the
$S$-stable lattices between the two bounds.
Consequently only finitely many $L^\times$-orbits occur.

Let $\tau_L$ be a uniformizer and put $e_L=e(L/F)$.
Write $\tau_L^{e_L}=\varpi_Fu$ with $u\in\OO_L^\times$.
The unit $u$ fixes every stable lattice, while the central
scalar $\varpi_F$ fixes every reduced vertex. Hence the
$L^\times$-orbit of any stable vertex has at most $e_L$
elements. The whole stable vertex set is therefore finite.
\end{proof}

\begin{lemma}\label{HD:lem:finite}
The vertices fixed by $T_0$ are precisely $\VV(\OO_L)$, and
$C=\Fix_{\Bld(G)}(T_0)$ is the finite convex subcomplex with
that vertex set.
\end{lemma}
\begin{proof}
For $\ell\in L^\times$, reduced norm restricts to the field norm,
so $v_F(\Nrd(\ell))=f(L/F)v_L(\ell)$.
Thus a unit of $\OO_L$ fixing a lattice class fixes the lattice
itself, by Lemma~\ref{HD:lem:hd-precise-normalizer}.
Fixation by all units is equivalent to $\OO_L$-stability:
for $a\in\pp_L$, use $a=(1+a)-1$.
These units have zero norm valuation and preserve vertex types.
Their fixed set is consequently a subcomplex, whose vertices
form the finite set of Lemma~\ref{HD:hd:finite-search}.
Every isometry fixing the endpoints of a geodesic fixes that
geodesic, hence their common fixed set is convex.
\end{proof}

\subsection{Integral conjugacy orbits and stable lattices}
\label{HD:sec:integral-correspondence}

Put $\Lambda_0=\OO_D^N$, $y_0=[\Lambda_0]$,
$\mathfrak M_0=M_N(\OO_D)$, $K_0=\GL_N(\OO_D)$ and
$\mathcal N_0=N_G(\mathfrak M_0)$.
Write $\operatorname{Emb}_{\OO_F}(\OO_L,\mathfrak M_0)$ for the
unital $\OO_F$-algebra embeddings. Each extends to an $F$-embedding
of $L$ into $A$. The normalizer $\mathcal N_0$ acts on these
embeddings by conjugation.

\begin{definition}\label{def:integral-polynomial-orbits}
For a monic irreducible polynomial $P\in\OO_F[X]$ of degree $Nd$,
let
\[
 \mathcal X_P(\mathfrak M_0)
 =\{a\in\mathfrak M_0:\operatorname{ch}^{\mathrm{red}}_a=P\}.
\]
Its \emph{integral polynomial orbit set} is
$\mathcal N_0\backslash\mathcal X_P(\mathfrak M_0)$, where
$\mathcal N_0$ acts by conjugation.
\end{definition}

The embedding-orbit description below is intrinsic to $\OO_L$.
To obtain a characteristic-polynomial description, choose
$\gamma\in\OO_L$ satisfying $\OO_F[\gamma]=\OO_L$, and let
$P_\gamma\in\OO_F[X]$ be its minimal polynomial over $F$.
Then $\OO_F[X]/(P_\gamma)\simeq\OO_L$.
If instead $F[\gamma]=L$ but
$\OO_F[\gamma]\subsetneq\OO_L$, the set of integral matrices
with reduced characteristic polynomial $P_\gamma$ describes
embeddings of the order $\OO_F[\gamma]$, rather than necessarily
embeddings of $\OO_L$.

\begin{proposition}
\label{HD:prop:hd-integral-orbit-dictionary}\label{HD:prop:integral-dictionary}
There are natural bijections
\begin{align*}
 \mathscr S_L:=L^\times\backslash\VV(\OO_L)
 &\ \simeq\ L^\times\backslash
    \{\mathfrak M:\mathfrak M\text{ maximal in }A,
                       \ \OO_L\subset\mathfrak M\}\\
 &\ \simeq\ \mathcal N_0\backslash
       \operatorname{Emb}_{\OO_F}(\OO_L,\mathfrak M_0).
\end{align*}
The first map sends $[\Lambda]$ to $\End_{\OO_D}(\Lambda)$.
For the second, choose $g$ with $[\Lambda]=g y_0$ and send it to
the conjugacy class of $x\mapsto g^{-1}xg$ on $\OO_L$.

If $\gamma\in\OO_L$ satisfies $\OO_F[\gamma]=\OO_L$ and has
minimal polynomial $P_\gamma\in\OO_F[X]$, there is consequently
a bijection
\begin{equation}\label{HD:eq:hd-polynomial-orbits}
 \mathscr S_L\xrightarrow{\ \sim\ }
 \mathcal N_0\backslash\mathcal X_{P_\gamma}(\mathfrak M_0),
 \qquad L^\times(g y_0)\longmapsto[g^{-1}\gamma g].
\end{equation}
\end{proposition}

\begin{proof}
Every maximal order of $A$ is the endomorphism order of an
$\OO_D$-lattice. Two such lattices determine the same maximal
order if and only if they represent the same vertex, by
Lemma~\ref{HD:lem:hd-precise-normalizer}. Moreover, the inclusion
$\OO_L\subseteq\End_{\OO_D}(\Lambda)$ is equivalent to the
$\OO_L$-stability of $\Lambda$.

To describe the second bijection, set
\[
 \mathcal E_L=
 \{g\in G:g^{-1}\OO_Lg\subset\mathfrak M_0\}.
\]
Then $\mathcal E_L/\mathcal N_0$ is exactly
$\VV(\OO_L)$, via $g\mapsto g y_0$.
Every $F$-embedding of $L$ into $A$ is of the form
$x\mapsto g^{-1}xg$ for some $g\in G$, by the Skolem--Noether
theorem (see \cite[Chap.~VIII, \S~14, no.~3, Cor.~1]{BourbakiAlgVIII}).
Since $L$ is a maximal subfield of $A$, its centralizer in $G$
is $C_G(L)=L^\times$.
Thus both orbit sets in the assertion are
\[
 L^\times\backslash\mathcal E_L/\mathcal N_0.
\]

Finally an element of $\mathcal X_{P_\gamma}(\mathfrak M_0)$
has minimal polynomial $P_\gamma$: its minimal
polynomial is a nonconstant divisor of this irreducible polynomial.
It therefore defines an embedding of $L=F[\gamma]$ into $A$.
The embedding takes $\OO_L$ into $\mathfrak M_0$ if and only if
the image of $\gamma$ lies in $\mathfrak M_0$.
This proves \eqref{HD:eq:hd-polynomial-orbits}.
\end{proof}

\begin{remark}
\label{HD:rem:hd-lattice-versus-vertex-orbits}
Replacing $\mathcal N_0$ by $K_0$ gives
$L^\times\backslash\mathcal E_L/K_0$, which parametrizes
$L^\times$-orbits of actual stable lattices.
Passing to vertices further quotients by lattice shifts.
The induced action factors through
$\mathcal N_0/(F^\times K_0)\simeq\mathbf Z/d\mathbf Z$,
this action may have nontrivial stabilizers, hence the number
of vertex orbits cannot, in general, be obtained by dividing
the number of lattice orbits by $d$.
For example, when $N=1$ and $L/F$ is the unramified maximal
subfield of $D$, a Teichmuller generator has $d$ distinct
$\OO_D^\times$-conjugacy classes of integral conjugates, distinguished
by their residues, but just one $D^\times$-conjugacy class.
The reduced building has one vertex, in agreement with the
normalizer quotient.
By contrast, if $N=1$, $d>1$, and $L/F$ is a totally ramified
maximal subfield, then
$L^\times\backslash D^\times/\OO_D^\times$ has one element.
The entire nontrivial cyclic group
$\mathcal N_0/(F^\times K_0)\simeq\mathbf Z/d\mathbf Z$
fixes this element, so the action is not free.
\end{remark}

\subsection{Stable-lattice coordinates and orbit counts}
\label{HD:sbg:section}

We begin with the fixed-point geometry of a totally ramified
maximal field, which provides the model for the general
centralizer-building argument.

\begin{lemma}
\label{HD:wg:totally-ramified-alcove}
Suppose $N\ge2$ and that $L/F$ is a finite separable totally
ramified maximal subfield of $M_N(D)$. Then every $L$-pure
hereditary order $\A$ has strict $D$-period $N$, and any
uniformizer $\tau$ of $L$ has $v_\A(\tau)=1$.
The fixed subcomplex $C$ is exactly the closed alcove of
$\A$. It has $N$ vertices, cyclically permuted by $\tau$,
and
\begin{equation}\label{HD:wg:totally-ramified-c}
 \#\bigl(L^\times\backslash\VV(\OO_L)\bigr)=1.
\end{equation}
\end{lemma}

\begin{proof}
Let $r_\A$ be the strict $D$-period of the lattice chain,
and normalize $v_\A$ so that a normalizer element of
valuation one shifts the chain by one place. A strict
chain in $D^N$ satisfies $1\le r_\A\le N$, and
$v_\A(\varpi_F)=d r_\A$.
Since $L^\times$ normalizes the chain and $\OO_L^\times$
is compact, all its units have chain shift zero.
Total ramification gives $[L:F]=e(L/F)=Nd$ and
$\tau^{Nd}=\varpi_F u$ with $u\in\OO_L^\times$.
Therefore
\[
 Nd\,v_\A(\tau)=d r_\A,
 \qquad v_\A(\tau)=r_\A/N\in\mathbf Z_{>0}.
\]
It follows that $r_\A=N$ and $v_\A(\tau)=1$.
The hereditary facet is consequently an alcove.

Write its chain as $(\Lambda_i)_{i\in\mathbf Z}$, with
\[
 \tau\Lambda_i=\Lambda_{i+1},\qquad
 \Lambda_{i+N}=\Lambda_i\mathfrak p_D.
\]
All its vertices are $T_0$-fixed. At a chain vertex $y$,
the quotient $\Lambda_i/\Lambda_i\mathfrak p_D$ has the
complete descending flag induced by
$\Lambda_i,\ldots,\Lambda_{i+N}$.
The reduction $\overline\tau$ lowers this flag by one
and induces a nonzero map between consecutive one-dimensional
graded pieces. Thus it is a regular nilpotent endomorphism
of the right $k_D$-space of dimension $N$.
Its only invariant subspace of each dimension is the
corresponding member of this flag.

It follows that the only $T_0$-fixed neighbors of $y$ are
the other vertices of the same alcove: a fixed neighbor
defines a subspace invariant under $1+\overline\tau$,
and hence under $\overline\tau$.
If there were a stable vertex outside this alcove, the
segment from an interior point of the alcove to that
vertex would first pass through an exterior simplex.
Type preservation would make its vertices $T_0$-fixed,
including an exterior vertex adjacent to an alcove vertex.
This contradicts the direct calculation. Hence $C$ is exactly
the closed alcove. The uniformizer cycles its chain vertices,
so there is a single field orbit.

\end{proof}

We now pass to the maximal unramified subextension of a
general parameter field. The corresponding centralizer building
reduces the stable-vertex geometry to the totally ramified case.

Let \(L/F\) be a finite separable maximal subfield of
\(A=M_N(D)\), and let \(E/F\) be its maximal unramified
subextension. Write \(B=C_A(E)\), let \(\tau\) be a
uniformizer of \(L\), and let \(\A\) be an \(L\)-pure
hereditary order with radical \(\PP\) and \(D\)-period
\(r_{\A}\). Put
\[
 C=\Fix_{\mathcal B(A^\times)}(\OO_L^\times).
\]
The centralizer-building map is the affine, \(B^\times\)-
equivariant bijection
\[
 j_E:\mathcal B(A^\times)^{E^\times}
                 \longrightarrow\mathcal B(B^\times)
\]
of \cite[Theorem~5.2]{Skod}, which cites
Broussous--Lemaire's Theorem~II~1.1.
Its filtration compatibility at depth zero identifies
the order at \(j_E(x)\) with the intersection of the
order at \(x\) and \(B\).

\begin{lemma}
\label{HD:udg:centralizer-alcove}
The extension \(L/E\) is a totally ramified maximal
field extension in \(B\).
Let \(C_B\) be its stable alcove in \(\mathcal B(B^\times)\).
Then
\[
 C\subset\mathcal B(A^\times)^{E^\times},\qquad
 j_E(C)=C_B,\qquad
 \A_B:=\A\cap B
 \text{ is the Iwahori order of }C_B.
\]
\end{lemma}

\begin{proof}
Because \(E/F\) is unramified, its multiplicative group
is generated by \(\OO_E^\times\) and the central scalar
\(\varpi_F\). A point fixed by \(\OO_L^\times\) is
therefore fixed by \(E^\times\).
Equivariance and bijectivity of \(j_E\) give
\[
 j_E(C)=\Fix_{\mathcal B(B^\times)}(\OO_L^\times)=C_B,
\]
where the last equality is the totally ramified
stable-alcove lemma.

The barycenter \(x_{\A}\) of the facet of \(\A\) is
fixed by \(L^\times\). Its image under \(j_E\) is
therefore the unique \(L^\times\)-fixed point in \(C_B\):
the barycenter of \(C_B\), since \(\tau\) cyclically
permutes its vertices. Depth-zero filtration
compatibility now identifies \(\A\cap B\) with its
Iwahori order.
\end{proof}

Write $I_B:=\A_B^\times\subseteq B^\times$ for the Iwahori
subgroup corresponding to $C_B$.

\begin{lemma}
\label{HD:clg:stable-pointwise}
The group \(I_B\) fixes \(C\) pointwise.
\end{lemma}

\begin{proof}
The group \(I_B\) fixes its alcove \(C_B\) pointwise.
The \(B^\times\)-equivariant bijection
\[
 j_E:\mathcal B(A^\times)^{E^\times}
                \longrightarrow\mathcal B(B^\times)
\]
takes \(C\) onto \(C_B\), by
Lemma~\ref{HD:udg:centralizer-alcove}.
Its equivariance and injectivity imply that \(I_B\)
fixes every point of \(C\).
\end{proof}

We now derive explicit stable-lattice coordinates from this
centralizer geometry. Write \(B\simeq M_m(D_E)\) and put
\(d_B=\operatorname{ind}(D_E)\). The relevant degree formulas are
\[
 f=[E:F],\qquad g=\gcd(f,d),\qquad
 d_B=d/g,\qquad m=Ng/f,\qquad \rho=N/m=f/g.
\]
Thus \(N=m\rho\).
The proof below verifies these formulas directly from
the division-centralizer building and the irreducible
modules of \(k_E\otimes_{k_F}k_D\).
In particular
\[
 e=[L:E]=m d_B,\qquad h_0=\gcd(m,g).
\]
Let \(\PP=\operatorname{rad}(\A)\), and for integers $a\ge1$
put $U_\A^a=1+\PP^a$. The centralizer order $\A_B$ and the
stable subcomplex $C$ retain the meanings fixed above.

\begin{proposition}
\label{HD:sbg:block-geometry}
There is a decomposition
\[
 V=\bigoplus_{i=0}^{m-1}V_i,\qquad \dim_D V_i=\rho,
\]
and a choice of lattices \(M_i\subset V_i\), such that
every \(\OO_L\)-stable right \(\OO_D\)-lattice is uniquely
of the form
\begin{equation}\label{HD:sbg:stable-lattices}
 \Lambda(n)=\bigoplus_{i=0}^{m-1}M_i\mathfrak p_D^{n_i},
 \qquad
 n_0\ge n_1\ge\cdots\ge n_{m-1}\ge n_0-g.
\end{equation}
Two such lattices \(\Lambda(n)\) and \(\Lambda(n')\) represent
the same vertex in the reduced Bruhat--Tits building if and
only if \(n'_i=n_i+c\) for every \(i\), for some integer \(c\).

In a \(D\)-basis of the \(M_i\), grouped into \(m\) blocks
of size \(\rho\), the order and all its radical powers are
\begin{equation}\label{HD:sbg:block-filtration}
 \A_{ij}
   =M_\rho\!\left(\mathfrak p_D^{\lceil g(j-i)/m\rceil}\right),
 \qquad
 (\PP^s)_{ij}
   =M_\rho\!\left(
       \mathfrak p_D^{\left\lceil
          (h_0s+g(j-i))/m\right\rceil}\right)
 \quad(s\in\mathbb Z).
\end{equation}
Consequently
\begin{equation}\label{HD:sbg:period}
 r_{\A}=\frac{m}{h_0},\qquad
 t=v_\A(\tau_L)=\frac{g}{h_0},\qquad
 v_\A(\varpi_F)=et=\frac{d_Bgm}{h_0}.
\end{equation}
The successive residue blocks of \(\A\) have dimension
\(\rho h_0\) over \(k_D\).
\end{proposition}

\begin{proof}
Choose matrix units in \(B=M_m(D_E)\) so that
\(\A_B\) is standard lower-triangular Iwahori modulo
\(\mathfrak p_{D_E}\), and let \(e_i\) be the diagonal
matrix idempotents.  Put \(V_i=e_iV\).
The matrix units identify the \(V_i\) as \(E\)-\(D\)
bimodules, so each has \(D\)-dimension \(N/m=\rho\).
The centralizer of \(E\) on \(V_i\) is the division
algebra \(D_E\).

There is an \(\OO_E\)-stable \(\OO_D\)-lattice in \(V_i\):
starting with any lattice, sum its translates by the
finite Teichmuller group of \(E\), which generates
\(\OO_E\) over \(\OO_F\).
Because \(E/F\) is unramified, its class is
\(E^\times\)-fixed.
The centralizer-building theorem
\cite[Theorem~5.2]{Skod} identifies the \(E^\times\)-fixed
building of \(\operatorname{GL}_D(V_i)\) with the
one-point building of \(D_E^\times\).
It follows that all \(\OO_E\)-stable lattices in \(V_i\)
are homothetic.  Choose one, denoted \(M_i\), and choose
these lattices compatibly with the matrix-unit
identifications.

This also verifies the degree formulas in the setup.
The \(k_E\)-action on \(M_i/M_i\mathfrak p_D\) has
no proper nonzero \(k_D\)-subspace invariant under it:
such a subspace would lift to a second
\(\OO_E\)-stable lattice class in \(V_i\).
Since
\[
 k_E\otimes_{k_F}k_D
   \simeq\prod_{r=1}^{g}
       \mathbb F_{q_F^{\operatorname{lcm}(f,d)}},
\]
each irreducible module has \(k_D\)-dimension \(f/g\).
Hence \(\rho=f/g\), and \(m=Ng/f\).
The double-centralizer dimension identity then gives
\(d_B=d/g\).

Let \(\Pi_E\) be a uniformizer of \(D_E\).
It preserves this unique homothety class, so
\[
 \Pi_E M_i=M_i\mathfrak p_D^u
\]
for an integer \(u\).  Reduced-norm restriction gives
\[
 v_F\!\left(\operatorname{Nrd}_{\operatorname{End}_D(V_i)/F}
                  (\Pi_E)\right)
 =
 v_F\!\left(N_{E/F}
            \operatorname{Nrd}_{D_E/E}(\Pi_E)\right)=f.
\]
On a right \(D\)-space of dimension \(\rho\), a lattice
homothety shift by \(u\) has reduced-norm valuation
\(\rho u\).  Therefore \(u=f/\rho=g\).
The group \(\OO_{D_E}^{\times}\), being compact, fixes
each \(M_i\) exactly.  Thus
\[
 \mathfrak p_{D_E}^{\,a}M_i
       =M_i\mathfrak p_D^{ga}\qquad(a\in\mathbb Z).
\]

The group $I_B=\A_B^\times$ fixes every stable vertex,
by Lemma~\ref{HD:clg:stable-pointwise}.  For a lattice $\Lambda$
representing such a vertex, this fixation is exact because $I_B$
is compact.  We claim that each diagonal idempotent $e_i$
preserves $\Lambda$, without a restriction on the residue
characteristic.

If $|k_{D_E}|>2$, choose $a\in\OO_{D_E}^\times$ with
$a-1\in\OO_{D_E}^\times$, and set
\[
 h_i=1+(a-1)e_i,\qquad
 v_i=1+\bigl((a-1)^{-1}-1\bigr)e_i.
\]
These are diagonal units in $I_B$ and satisfy
$v_i(h_i-1)=e_i$.  As both $h_i$ and $v_i$ preserve
$\Lambda$, it follows that $e_i\Lambda\subseteq\Lambda$.

The exceptional case $|k_{D_E}|=2$ forces $q_F=2$ and
$f=d_B=1$, hence $d=1$, $E=F$, and $L/F$ is totally
ramified.  In this case, the stable vertices are precisely the
vertices of the standard $I_B$-alcove, by
Lemma~\ref{HD:wg:totally-ramified-alcove}.  Its ordinary Iwahori-lattice coordinates
are precisely \eqref{HD:sbg:stable-lattices} with $g=1$
and $m=N$, and the subsequent filtration formulas are
those of the standard Iwahori chain.  We may therefore
continue with the general case, in which the idempotents
preserve $\Lambda$, giving
\[
 \Lambda=\bigoplus_i e_i\Lambda.
\]
Each summand is \(\OO_E\)-stable, so it is
\(M_i\mathfrak p_D^{n_i}\).
The lower off-diagonal entries of \(I_B\), which range
over \(\OO_{D_E}\), impose \(n_i\ge n_{i+1}\).
Its upper entries range over \(\mathfrak p_{D_E}\),
which imposes \(n_0-n_{m-1}\le g\).
These are exactly \eqref{HD:sbg:stable-lattices}.
Conversely those inequalities make the lattice
\(I_B\)-stable, hence \(\OO_L\)-stable because
\(\OO_L^\times\subset I_B\).

The same coordinates describe the entire real simplex:
\[
 x_0\ge x_1\ge\cdots\ge x_{m-1}\ge x_0-g
 \quad\bmod\mathbb R(1,\ldots,1).
\]
To identify the vertices of this simplex without assuming
that $j_E$ preserves vertices, consider the \(m\) extreme
lattices with exponent vectors
\((g,\ldots,g,0,\ldots,0)\), including the all-zero
vector.
Intersecting their endomorphism orders with \(B\)
gives the \(m\) standard maximal orders at the
vertices of \(C_B\), since a block shift by \(g\)
is a shift by \(\Pi_E\) over \(D_E\).
Depth-zero compatibility therefore identifies their
\(j_E\)-images with precisely those vertices.
The map \(j_E\) is affine and bijective and satisfies
\(j_E(C)=C_B\), so its inverse image is the displayed
simplex.
The strict centralizer shift of \(\tau_L\) is one.
Modulo \(I_B\), its action is the cyclic Iwahori
normalizer, so its action on these coordinates is
\[
 (x_0,\ldots,x_{m-1})
 \longmapsto
 (x_{m-1}+g,x_0,\ldots,x_{m-2}).
\]
Its unique fixed point in the reduced simplex has
coordinates \(x_i=-gi/m\), up to a common translation.
The barycenter of the facet of the \(L\)-pure order
\(\A\) is this point: it is \(L^\times\)-fixed, and
the centralizer-building bijection makes such a point
unique.
The order of this lattice function has precisely the
entry ideals stated in \eqref{HD:sbg:block-filtration}.

The fractions \(gi/m\) have \(m/h_0\) distinct
fractional parts, each repeated \(h_0\) times.
Each block has \(\rho\) coordinates, so \(\A\) is
principal, of period \(m/h_0\) and residue block
dimension \(\rho h_0\).
Advancing the strict lattice chain gives the radical
formula in \eqref{HD:sbg:block-filtration}.
Finally
\[
 v_\A(\tau_L)
 =\frac{d\,r_\A}{e}
 =\frac{g}{h_0},
\]
which proves \eqref{HD:sbg:period}.
\end{proof}

\begin{corollary}
\label{HD:sbg:sharp-threshold}
Put
\begin{equation}\label{HD:sbg:ell}
 \ell_{\rm st}
   =\left\lceil\frac{(g-1)(m-1)}{h_0}\right\rceil
   =1+\frac{gm-g-m}{h_0},
 \qquad
 c_{\rm st}=1+\frac{g(m-1)}{h_0}.
\end{equation}
For integers \(s\ge0\),
\[
 \PP^s\subset\operatorname{End}_{\OO_D}(\Lambda_y)
 \quad\text{at every stable vertex }y
 \quad\Longleftrightarrow\quad s\ge\ell_{\rm st}.
\]
For integers \(s\ge1\),
\[
 \PP^s\subset
   \operatorname{rad}\operatorname{End}_{\OO_D}(\Lambda_y)
 \quad\text{at every stable vertex }y
 \quad\Longleftrightarrow\quad s\ge c_{\rm st}.
\]
Thus \(\ell_{\rm st}=c_{\rm st}-r_\A\).
For \(s\ge1\), the ordinary containment is equivalently
the assertion that \(U_\A^s\) fixes every stable vertex.
\end{corollary}

\begin{proof}
The block size \(\rho\) does not affect the entry comparison.
At \(\Lambda(n)\) the target
\((i,j)\)-block ideal is
\(M_\rho(\mathfrak p_D^{n_i-n_j})\).
For \(i<j\), its largest possible exponent is \(g\),
the strongest inequality in
\eqref{HD:sbg:block-filtration} occurs at \(j-i=1\) and is
\[
 h_0s\ge m(g-1)-g+1=(m-1)(g-1).
\]
For \(i>j\), the largest exponent is zero, the
strongest inequality, at \(i-j=m-1\), is the same.
Both extrema occur at stable lattices, so the bound
is exact.
Adding one to every target exponent gives
\(h_0s\ge g(m-1)+1\), hence the claimed radical bound.
The diagonal blocks give no stronger inequality.
If ordinary containment fails with \(s\ge1\), an
off-diagonal matrix unit in \(\PP^s\) witnessing that
failure gives an element \(1+X\in U_\A^s\) which
does not preserve the lattice.
Finally \(h_0\) divides \(gm-g-m\), so
\[
 \left\lceil\frac{gm-g-m+1}{h_0}\right\rceil
       =1+\frac{gm-g-m}{h_0}.
\]
\end{proof}

\begin{corollary}
\label{HD:sbg:field-orbits}
Stable vertices correspond to nonnegative integer \(m\)-tuples
with sum \(g\), via
\[
 (n_i)\longmapsto
 (n_0-n_1,\ldots,n_{m-2}-n_{m-1},
                 g+n_{m-1}-n_0).
\]
The field \(L^\times\) acts by cyclic rotation.
In particular
\[
 \#\bigl(L^\times\backslash\VV(\OO_L)\bigr)
 =\frac1m\sum_{k\mid h_0}\varphi(k)
       \binom{(m+g)/k-1}{m/k-1}.
\]
\end{corollary}

\begin{proof}
The coordinate bijection and cyclic action were
proved in Proposition~\ref{HD:sbg:block-geometry}.
A rotation of order \(k\mid m\) fixes a composition
precisely when it repeats a block \(k\) times, this
requires \(k\mid g\) and leaves
\(\binom{(m+g)/k-1}{m/k-1}\) choices.
Burnside's formula proves the assertion.
\end{proof}

\section{Simple types and building geometry}\label{HD:sec:statement}

This section develops the simple-type and building-theoretic
tools needed for the classification of archetypes. We first
study intertwining and atypicality, and then establish the
centralizer fixed-point criterion used in the exhaustion argument.
\subsection{Intertwining and atypicality}
Retain the positive-level simple stratum $[\A,n,0,\beta]$ and
separable maximal parameter field $L=F[\beta]$ fixed in the
Introduction (Section~\ref{unified:sec:intro}). We use $\PP=\rad(\A)$ and $U_\A^a=1+\PP^a$ as
above. The set $\mathcal C(\beta,0,\A)$ denotes the simple
characters attached to the stratum, fix
$\theta\in\mathcal C(\beta,0,\A)$ and its associated maximal
simple type $(J,\lambda)$. For a representation $\tau$ of a
compact open subgroup $K$, write
\[
 I_G(\tau)=\{g\in G:\Hom_{K\cap{}^gK}
                   (\tau,{}^g\tau)\ne0\}.
\]
Set
\[
 q=-k_0(\beta,\A),\qquad s=\lceil q/2\rceil,\qquad
 h=\lfloor q/2\rfloor+1,\qquad U=J^s(\beta,\A),
 \qquad T_0=\OO_L^\times.
\]
The following proposition records the precise maximal-field
formulas for the simple-character filtration groups.

\begin{proposition}
\label{HD:hd:half-critical-factorization}
Let $\theta\in\mathcal C(\beta,0,\mathfrak A)$, and let
$(J,\lambda)$ be an associated maximal simple type. Put $\Theta=\theta|_{H^h(\beta,\mathfrak A)}$.
Then:
\begin{enumerate}
\item
The group $U$ is normalized by $L^\times$, and
\[
 J=\mathcal O_L^\times U,\qquad
 J^1=U_L^1U,\qquad
 H^h\subset U\subset U_{\mathfrak A}^s.
\]
Moreover $U_L^1\subset H^1(\beta,\mathfrak A)$.
\item
The representation $\lambda|_{J^1}$ is irreducible,
$\lambda|_{H^1}$ is a multiple of $\theta$, and
\[
 I_G(\Theta)=UL^\times U=L^\times U.
\]
\item
Writing $\boldsymbol J=L^\times U$, one has
\[
 I_G(\lambda)=\boldsymbol J.
\]
The representation $\lambda$ extends to $\boldsymbol J$,
and every such extension $\Lambda$ has irreducible
supercuspidal compact induction
$\operatorname{c\!-\!Ind}_{\boldsymbol J}^G\Lambda$.
\end{enumerate}
\end{proposition}

\begin{proof}
This is the maximal-parameter-field specialization of the
standard simple-character and maximal-simple-type results.
Since $C_A(L)=L$ and $\A\cap L=\OO_L$, the recursive
simple-order formulas of \cite[Proposition~3.42]{Secherre}
give
$J=\OO_L^\times J^s(\beta,\A)$,
$J^1=U_L^1J^s(\beta,\A)$, and
$U_L^1\subset H^1(\beta,\A)$.
Normalization by $L^\times$ is
\cite[Proposition~3.43]{Secherre}, the inclusions
$H^h\subset U\subset U_\A^s$ follow from the defining
filtrations. In particular, $J/J^1\simeq k_L^\times$.
The Heisenberg and $\beta$-extension construction then
gives $\lambda=\kappa\otimes\sigma$, with
$\lambda|_{J^1}$ irreducible and
$\lambda|_{H^1}$ $\theta$-isotypic, here $\sigma$ is a
character because $k_L^\times$ is cyclic.

Apply \cite[Theorem~3.50]{Secherre} to the
restriction $\Theta=\theta|_{H^h(\beta,\A)}$, where
$h=\lfloor q/2\rfloor+1$. As the centralizer of $L$ in
$A$ is $L$, its half-critical intertwining formula becomes
\[
 I_G(\Theta)=J^s(\beta,\A)L^\times
                  J^s(\beta,\A)=L^\times U.
\]
An intertwiner of $\lambda$ must intertwine $\Theta$.
Conversely, the intertwining property of a
$\beta$-extension \cite[Section~5.5]{SSIV}, together with
the trivial conjugation action of $L^\times$ on
$J/J^1\simeq k_L^\times$, shows that every element of
$L^\times U$ intertwines $\lambda$. Thus
$I_G(\lambda)=L^\times U$.
Finally $(L^\times J)/J\simeq\mathbb Z$ permits the
extension of $\lambda$ to $\bJ=L^\times J$, and the
maximal-simple-type theorem
\cite[Corollary~5.22]{SSIV} gives irreducible
supercuspidal compact induction. Two such extensions
differ by a character of this cyclic quotient, hence by
an unramified twist of $G$. \end{proof}

In particular, Proposition~\ref{HD:hd:half-critical-factorization}
gives the intertwining identity
\begin{equation}\label{HD:eq:half-intertwining}
 H^h\subset U,\qquad I_G(\theta|_{H^h})=\bJ.
\end{equation}
For a minimal stratum $q=n$, $U=U_\A^{\lceil n/2\rceil}$,
$H^h=U_\A^{\lfloor n/2\rfloor+1}$, and the character is
$\psi_\beta(1+X)=\psi_F(\Trd_{A/F}(\beta X))$.

We next use the intertwining control to exclude Mackey
components on which an auxiliary character becomes invisible.
If a character $\xi$ of $L^\times$ is trivial on $L^\times\cap U$,
its inflation to $\bJ=L^\times U$ is
\begin{equation}\label{HD:eq:inflate}
 \widetilde\xi(\ell u)=\xi(\ell)\qquad(\ell\in L^\times,\ u\in U).
\end{equation}
Normalization of $U$ by $L^\times$ makes this well defined.
\begin{lemma}\label{HD:lem:twist}
Let $\xi$ be any character with
$\xi|_{T_0}\ne1$ and $\xi|_{L^\times\cap U}=1$, and let
$\widetilde\xi$ be \eqref{HD:eq:inflate}. Then
\[
 \pi_\xi=\cInd_{\bJ}^G(\Lambda\otimes\widetilde\xi)
\]
is irreducible and supercuspidal, and is not inertially equivalent
to $\pi$.
If $\widetilde\xi|_{J\cap K_z}=1$, the entire representation
\[
 M_z=\Ind_{J\cap K_z}^{K_z}(\lambda|_{J\cap K_z})
\]
occurs in both $\pi|_{K_z}$ and $\pi_\xi|_{K_z}$.
\end{lemma}
\begin{proof}
Put $\Lambda_\xi=\Lambda\otimes\widetilde\xi$.
Both $\Lambda$ and $\Lambda_\xi$ act on $H^h\subset U$ by
the same scalar character $\Theta=\theta|_{H^h}$.
Any intertwiner of either representation, or a mixed intertwiner
between them, must intertwine this scalar character on
$H^h\cap gH^h g^{-1}$.
Equation \eqref{HD:eq:half-intertwining} therefore puts it in $\bJ$.
In particular $I_G(\Lambda_\xi)=\bJ$.
The subgroup $\bJ$ is open and compact modulo the center,
and $\Lambda_\xi$ is irreducible with a central character.
The compact-mod-center Mackey irreducibility criterion gives
irreducibility and supercuspidality of $\pi_\xi$ (see
\cite{Kutzko77}).

Suppose $\pi_\xi\simeq\pi\otimes\chi_{\rm ur}$ for an unramified
character of $G$. Mackey theory supplies a mixed intertwiner of
$\Lambda_\xi$ and $\Lambda\otimes\chi_{\rm ur}|_{\bJ}$.
The character $\chi_{\rm ur}$ is trivial on compact subgroups, so
the same scalar-character argument puts this intertwiner in $\bJ$.
Both representations are defined on $\bJ$, and conjugation by an
element of $\bJ$ does not change their isomorphism classes.
Restriction to $J$ consequently gives
\[
 \lambda\simeq\lambda\otimes\widetilde\xi|_J.
\]
On $H^1$, the first representation acts by the scalar character
$\theta$. Thus $\widetilde\xi|_{H^1}=1$, in particular
$\xi|_{U_L^1}=1$. Since $\widetilde\xi$ is also trivial on $U$,
it is trivial on $J^1=U_L^1U$.
An intertwining isomorphism for the last display then commutes with
the irreducible $\eta=\lambda|_{J^1}$, so Schur's lemma makes it
scalar. The isomorphism forces $\widetilde\xi|_J=1$, contradicting
$\xi|_{T_0}\ne1$.

Finally, for every compact subgroup $K$,
\begin{equation}\label{HD:eq:compact-intersection}
 \bJ\cap K=J\cap K.
\end{equation}
Indeed, if $\ell u\in\bJ$ is in a compact subgroup, its norm
valuation is zero. On the maximal field $L$, reduced norm is
$N_{L/F}$, so
$v_F(\Nrd(\ell))=f(L/F)v_L(\ell)$.
Hence $\ell\in T_0$.
The identity Mackey summands for $\pi$ and $\pi_\xi$ on $K_z$
are therefore identical when $\widetilde\xi|_{J\cap K_z}=1$.
\end{proof}

We next prove a character-exclusion lemma for inner forms using
the Bernstein decomposition, compare
\cite[Proposition~4.1]{Paskunas}.

\begin{lemma}
\label{HD:lem:q1-character-exclusion}
Let $G=\GL_N(D)$, and suppose
\[
 \pi=\cInd_{\boldsymbol J}^{G}\Lambda
\]
is irreducible supercuspidal.  Let $J\subset\boldsymbol J$ be
compact open, put $\lambda=\Lambda|_J$, and let $H\subset J$
be compact open such that $\lambda|_H$ is a multiple of a
character $\theta$.
Let $K$ be a compact open subgroup of $G$.  Suppose there is
a smooth character $\theta'$ of $H$ satisfying
\begin{equation}\label{HD:q1:character-exclusion-hypotheses}
 \theta'|_{H\cap K}=\theta|_{H\cap K},\qquad
 I_G(\theta',\theta)=\varnothing.
\end{equation}
Then every irreducible constituent of
\[
 M_K=\Ind_{J\cap K}^{K}(\lambda|_{J\cap K})
\]
is atypical for $[G,\pi]_G$.
\end{lemma}

\begin{proof}
Let $\tau$ be an irreducible constituent of $M_K$.
Since $M_K$ is semisimple, $\tau$ is a quotient of $M_K$.
Frobenius reciprocity then gives
\[
 \Hom_{J\cap K}(\lambda,\tau)\ne0.
\]
Restricting a nonzero map to $H\cap K$, where $\lambda$ is
$\theta$-scalar, and using the first condition in
\eqref{HD:q1:character-exclusion-hypotheses}, gives
\begin{equation}\label{HD:q1:local-theta-prime}
 \Hom_{H\cap K}(\theta',\tau)\ne0.
\end{equation}

Assume for contradiction that $\tau$ is typical for
$\mathfrak s=[G,\pi]_G$.  Put $P=\cInd_K^G\tau$.
The Bernstein decomposition (see \cite[Introduction]{SSVI}) gives
canonical projections $e_{\mathfrak t}$, where $\mathfrak t$ ranges
over the Bernstein inertial classes and $e_{\mathfrak t}P$
denotes the component of $P$ in the corresponding block.  The representation $P$ is cyclic: a function
supported on $K$, with any nonzero value in the irreducible
$K$-representation $\tau$, generates it.  Consequently every
nonzero direct summand $e_{\mathfrak t}P$ is cyclic and has
an irreducible quotient.  The latter assertion follows from
Zorn's lemma, since the union of a chain of proper submodules
cannot contain a cyclic generator.
Such a quotient $\sigma$ is also a quotient of $P$, so
\[
 \Hom_K(\tau,\sigma|_K)\ne0.
\]
Typicality forces $\sigma$ to belong to $\mathfrak s$.
Since it also belongs to $\mathfrak t$, we have
$\mathfrak t=\mathfrak s$.  Thus $P$ lies entirely in the
block $\mathfrak s$.

The identity double coset in the restriction of $P$ to $H$
is $\Ind_{H\cap K}^{H}(\tau|_{H\cap K})$.
Equation~\eqref{HD:q1:local-theta-prime} and Frobenius reciprocity
give a nonzero $\theta'$-vector $v\in P$.  Its cyclic
$G$-span lies in the same block and has an irreducible
quotient in which the image of $v$ remains nonzero: a
proper submodule cannot contain the generator $v$.
Every irreducible representation in the supercuspidal block
$[G,\pi]_G$ is an unramified twist of $\pi$.
Unramified characters are trivial on the compact group $H$,
so $\theta'$ occurs in $\pi|_H$.

Apply Mackey decomposition to the displayed compact
induction defining $\pi$.  For some $g\in G$ it gives
\[
 \Hom_{H\cap g\boldsymbol Jg^{-1}}
       (\theta',{}^g\Lambda)\ne0.
\]
On $H\cap gHg^{-1}$ the second representation is a
multiple of ${}^g\theta$.  Thus $g$ intertwines
$\theta'$ with $\theta$, contrary to the second condition
in~\eqref{HD:q1:character-exclusion-hypotheses}.
\end{proof}

\subsection{Centralizer buildings and fixed points}
\label{HD:udg:section}

We continue with the centralizer-building notation and the stable
alcove geometry established in Section~\ref{HD:sbg:section}.
In particular, $E/F$ is the maximal unramified subextension of
$L/F$, $B=C_A(E)$, $\A_B=\A\cap B$, and
$\PP_B=\rad(\A_B)$. We now give the fixed-point detector and
filtration comparison needed for the exhaustion argument.

\begin{lemma}
\label{HD:udg:detector}
Let \(\PP_B=\operatorname{rad}(\A_B)\), and let
\[
 v\in(1+\tau)(1+\PP_B^2).
\]
Then
\[
 \Fix_{\mathcal B(B^\times)}(v)=C_B.
\]
Consequently, if an ambient building point \(z\) is
fixed by \(E^\times\) and by \(v\), then \(z\in C\).
In particular this conclusion applies to a vertex
fixed by the Teichmuller group of \(E\) and by \(v\).
\end{lemma}

\begin{proof}
Both factors of \(v\) belong to \(\A_B^\times\), so
\(v\) fixes \(C_B\) pointwise.
At any vertex of this alcove, the strict ideal chain
gives a complete residue flag. The operator \(\tau\)
induces a nonzero map between each pair of consecutive
one-dimensional graded pieces. Writing
\[
 v-1=\tau+(v-(1+\tau))
\]
shows that the second summand raises that flag by at
least two steps. Thus the reduction of \(v-1\)
remains a regular nilpotent operator, with the same
unique invariant complete flag.
The \(v\)-fixed neighbors of any alcove vertex are
therefore precisely its neighbors belonging to the
alcove.

The element \(v\) is type-preserving.  A fixed point in the
relative interior of a simplex forces that simplex to be
preserved, as its vertices have distinct types, they are
fixed individually. Thus the fixed-point set is a simplicial
subcomplex. Since the Bruhat--Tits building is CAT(0), the fixed-point
set of $v$ is convex, hence connected (see
\cite[Chap.~II, Cor.~2.8(1)]{BridsonHaefliger}).
If this subcomplex contained a point outside \(C_B\), it
would contain a fixed exterior vertex. Its connected
1-skeleton would then contain an edge path from a vertex
of \(C_B\) to such a vertex, the first edge leaving \(C_B\)
would give a fixed exterior vertex adjacent to an alcove
vertex, contradicting the regular-nilpotent calculation.
This proves the fixed-set equality for all building points,
not merely for vertices.
For a division algebra \(B\) the building is already
a point, so the equality is immediate.
Equivariance of \(j_E\) proves the ambient conclusion.
Finally the integral Teichmuller group generates
\(\OO_E\) over \(\OO_F\), fixation by it is equivalent
to \(\OO_E\)-stability at a vertex, and \(\varpi_F\)
acts trivially on the reduced building.
\end{proof}

\begin{lemma}
\label{HD:udg:scale}
Set
\[
 t=v_{\A}(\tau)=\frac{d\,r_{\A}}{e(L/F)}.
\]
For every integer \(s\),
\[
 \PP^s\cap B=\PP_B^{\lceil s/t\rceil}.
\]
\end{lemma}

\begin{proof}
The valuation formula follows by comparing
\(\tau^{e(L/F)}\), which is a central uniformizer
times a unit of \(L\), with
\(v_{\A}(\varpi_F)=d r_{\A}\).
The centralizer lattice-sequence construction
\cite[Section~1.2]{SSVI} gives a possibly repeated
sequence \(\Gamma\) such that
\[
 \mathfrak P^s(\Gamma)=\PP^s\cap B
       \qquad(s\in\mathbb Z).
\]
Its strict image chain is that of the Iwahori order
\(\A_B\), by Lemma~\ref{HD:udg:centralizer-alcove}.
The normalizer identity in the same construction
shows that \(\tau\) shifts \(\Gamma\) by \(t\).
On its strict image chain \(\tau\) shifts by one,
by total ramification and maximality over \(E\).
Consequently every lattice of that strict chain is
repeated exactly \(t\) consecutive times in \(\Gamma\).
Indeed translating the indices by \(t\) maps the
interval of indices of any one lattice onto that
of its successor. After translating the starting index,
we can write
\[
 \Gamma_i=\Gamma^{\mathrm{str}}_{\lfloor i/t\rfloor},
 \qquad i\in\mathbf Z.
\]
For any integer \(a\), the conditions
\(x\Gamma_i\subseteq\Gamma_{i+a}\) for all indices
\(i=tj+r\), \(0\le r<t\), are equivalent to the strict-chain
condition with shift
\[
 \max_{0\le r<t}\left\lfloor\frac{r+a}{t}\right\rfloor
      =\left\lceil\frac at\right\rceil.
\]
It follows that
\(\mathfrak P^a(\Gamma)=\PP_B^{\lceil a/t\rceil}\)
for every \(a\in\mathbf Z\), including negative indices.
This proves the formula.
\end{proof}

\section{Proofs of the main theorems}\label{CL:sec:local}

The proof of Theorem~\ref{CL:thm:general-full-classification}
is organized in three steps. In Section~\ref{CL:sec:heisenberg-local},
we analyze the restriction of the Heisenberg representation and
establish the vertex coisotropy criterion that a stable vertex contributes a
typical constituent precisely when $W_y^\perp\subseteq W_y$.
In Section~\ref{CL:sec:stable}, we show that distinct
$L^\times$-orbits of stable vertices give distinct archetypes.
In Section~\ref{CL:sec:exhaustion}, we prove exhaustion by reducing
arbitrary typical Mackey components to stable vertices. Together,
these steps establish the bijection in Theorem~\ref{CL:thm:general-full-classification}.
The final two subsections establish two additional results:
Section~4.4 proves that, under (C) and $q_0\ge2$, the
stable-orbit parametrization is canonical and independent of the
chosen maximal simple type, while Section~4.5 proves the
coprime-ramification unicity theorem of
Theorem~\ref{CL:thm:coprime-unicity} by a separate argument.

\subsection{Finite Heisenberg restriction and the vertex coisotropy criterion}
\label{CL:sec:heisenberg-local}

The first step is the vertex coisotropy criterion for typicality. For a stable
vertex $y$ with $H\subseteq K_y$, we analyze the restriction of
the Heisenberg representation to $J\cap K_y$ and show that the corresponding
original Mackey component contains a typical constituent exactly
when $W_y^\perp\subseteq W_y$. This is the vertex coisotropy criterion used
in the archetype classification.

We retain the notation and maximal simple-type data of the
Introduction and Section~\ref{HD:sec:statement}. Let $\eta$ be
the Heisenberg representation of $J^1$ containing $\theta$, and
choose a beta-extension $\kappa$ of $\eta$ to $J$. Put
\[
 T=J/J^1\simeq k_L^\times,\qquad
 \lambda_\mu=\kappa\otimes\mu\quad(\mu\in\widehat T).
\]
The group $T$ is cyclic of order prime to $p$, and its
characters are inflated to $J$ when needed. Choose an extension
$\Lambda_\mu$ of $\lambda_\mu$ to the previously defined
$\bJ=L^\times J$, and set
\[
 \pi_\mu=\cInd_{\bJ}^G\Lambda_\mu,
 \qquad \scl_\mu=[G,\pi_\mu]_G.
\]
For some $\mu_0\in\widehat T$, the original type is
$\lambda\simeq\lambda_{\mu_0}$, so the original inertial
class satisfies $[G,\pi]_G=\scl_{\mu_0}$.

By Proposition~\ref{HD:hd:half-critical-factorization},
$I_G(\lambda)=\bJ=I_G(\theta|_{H^h})$. Since $\lambda|_H$
is $\theta$-isotypic, restriction of intertwiners gives
\[
 I_G(\lambda)\subseteq I_G(\theta)
 \subseteq I_G(\theta|_{H^h}),
\]
and hence $I_G(\theta)=\bJ$. The same maximal simple-type
results show that each $(J,\lambda_\mu)$ is an
$\scl_\mu$-type. The classes $\scl_\mu$ will be shown to
be pairwise distinct in Lemma~\ref{CL:lem:types}.

Let $y$ be an $\OO_L$-stable vertex and let $K=K_y$ be its maximal compact subgroup. We impose the additional hypothesis
\begin{equation}\label{CL:eq:local-hyp}
 H\subseteq K.
\end{equation}
We do not require $J\subseteq K$. Put
\[
 Q=J\cap K,\qquad Q^1=J^1\cap K.
\]
Since $\OO_L^\times\subset K$, the map $Q\to T$ is onto, with kernel $Q^1$. Moreover
\begin{equation}\label{CL:eq:intersection}
 \bJ\cap K=Q.
\end{equation}
Indeed, $\bJ=\langle\tau_L\rangle J$ and
$v_F(\Nrd(\tau_L))=f(L/F)>0$, whereas reduced-norm valuation is zero on any compact subgroup. Thus the component under discussion is
\begin{equation}\label{CL:eq:component}
 M_{K,\mu}=\Ind_Q^K(\lambda_\mu|_Q)\subseteq\pi_\mu|_K.
\end{equation}
The inclusion denotes the identity Mackey summand relative to these inducing data.

Fix a primitive $p$th root of unity $\zeta_p$. The finite vector
space $\mathsf V=J^1/H$ is symplectic over $\Fp$ via the
alternating form $b$ characterized by
\[
 \theta([\widetilde v,\widetilde w])=\zeta_p^{\,b(v,w)}.
\]
Thus $b$ is written additively, while the corresponding
commutator scalar is written multiplicatively. The quotient $T$
acts symplectically on $\mathsf V$. The subspace $W=Q^1/H$ is $T$-stable. Define
\begin{equation}\label{CL:eq:spaces}
 R=W\cap W^\perp,\qquad S=W^\perp/R,
 \qquad \delta=|S|^{1/2}.
\end{equation}
The induced form on $S$ is nondegenerate. Cardinalities, including $|R^T|$, count the zero vector.
Let $\widetilde R\subset J^1$ be the inverse image of $R$, and let $X_R$ be the set of characters of $\widetilde R$ extending $\theta$. The group $T$ acts on $X_R$ through $Q$.

We first relate the $Q$-restriction of the type to the
distinct inertial classes arising from residual-character twists.

\begin{lemma}\label{CL:lem:types}
Every irreducible representation of $J$ whose restriction to $H$
is $\theta$-isotypic is isomorphic to
$\lambda_\mu=\kappa\otimes\mu$ for a unique character
$\mu\in\widehat T$. Moreover, the associated supercuspidal
representations $\pi_\mu$ are pairwise inertially inequivalent.
\end{lemma}
\begin{proof}
Let $\tau$ be an irreducible $J$-representation whose
restriction to $H$ is $\theta$-isotypic. By uniqueness of the
Heisenberg representation above $\theta$, the restriction
$\tau|_{J^1}$ is $\eta$-isotypic. Put
\[
 M=\Hom_{J^1}(\eta,\tau).
\]
Since $\kappa$ extends $\eta$ to $J$, the formula
$ (j\cdot u)(v)=\tau(j)u(\kappa(j)^{-1}v)$
for $j\in J$, $u\in M$, and $v$ in the space of $\eta$
defines an action of $J$ on $M$ trivial on $J^1$.
Thus $M$ is a representation of $T=J/J^1$, and evaluation
gives a $J$-isomorphism
$\kappa\otimes M\simeq\tau$.
Irreducibility of $\tau$ makes $M$ irreducible.
Since $T$ is cyclic, $M$ is a one-dimensional character
$\mu\in\widehat T$, uniquely determined by $\tau$.
This proves the first assertion.

For $\mu_1\ne\mu_2$, inflate $\mu_2\mu_1^{-1}$
from $T\simeq k_L^\times$ to $\OO_L^\times$ and extend it
to a character $\xi$ of $L^\times$. Since
$L^\times\cap U\subseteq U_L^1$, the character $\xi$ is
trivial on $L^\times\cap U$ and nontrivial on
$\OO_L^\times$. The twist-exclusion
Lemma~\ref{HD:lem:twist} shows that
\[
 \cInd_{\bJ}^G(\Lambda_{\mu_1}\otimes\widetilde\xi)
\]
is not inertially equivalent to $\pi_{\mu_1}$.
Its inducing representation restricts to
$\lambda_{\mu_2}$ on $J$, so it differs from the chosen
$\Lambda_{\mu_2}$ by a character of $\bJ/J\simeq\mathbb Z$.
Such a character is the restriction of an unramified character
of $G$. Hence its compact induction is inertially equivalent
to $\pi_{\mu_2}$, proving the required separation.
\end{proof}

\begin{definition}\label{def:inertial-ambiguity}
Let $\Irr(Q\mid\theta)$ be the set of irreducible
$Q$-representations on which $H$ acts by the scalar character
$\theta$. For $\sigma\in\Irr(Q\mid\theta)$, define its
\emph{inertial ambiguity set} by
\begin{equation}\label{CL:eq:ambiguity}
 \mathcal A(\sigma)=
 \{\nu\in\widehat T:\Hom_Q(\sigma,\lambda_\nu|_Q)\ne0\}.
\end{equation}
\end{definition}
The set $\mathcal A(\sigma)$ records the residual-character
labels compatible with $\sigma$, the next proposition explains
when exactly one such label gives a type.

\begin{proposition}\label{CL:prop:branch}
For every $\sigma\in\Irr(Q\mid\theta)$, the representation
$\rho_\sigma=\Ind_Q^K\sigma$ is irreducible. Distinct $\sigma$ give nonisomorphic $\rho_\sigma$. These are precisely the irreducible $K$-representations whose
restrictions to $H$ contain $\theta$. For every such $\sigma$ and
$\mu\in\widehat T$,
\begin{equation}\label{CL:eq:branch-criterion}
 \rho_\sigma\text{ is an }\scl_\mu\text{-type}
 \quad\Longleftrightarrow\quad
 \mathcal A(\sigma)=\{\mu\}.
\end{equation}
Equivalently, $\Ind_Q^J\sigma$ is isotypic with irreducible constituent $\lambda_\mu$.
\end{proposition}
\begin{proof}
An element of $K$ intertwining two representations in $\Irr(Q\mid\theta)$ must intertwine $\theta$, by restriction to $H\cap{}^kH$. Thus it belongs to $K\cap\bJ=Q$. Consequently, only the identity double coset contributes to
the Mackey intertwining formula, and we obtain
\[
 \Hom_K(\Ind_Q^K\sigma,\Ind_Q^K\sigma')
   \simeq\Hom_Q(\sigma,\sigma').
\]
Finite-dimensional smooth representations of a compact group are semisimple, so this proves irreducibility and distinctness. If an irreducible $K$-representation contains $\theta$, its $\theta$-isotypic subspace is $Q$-stable. Choose an irreducible $Q$-subrepresentation there and apply Frobenius reciprocity to obtain the asserted description.

Since $H$ is normal in $J$ and $\theta$ is $J$-invariant, $H$ acts by $\theta$ on all of $\Ind_Q^J\sigma$. Lemma~\ref{CL:lem:types} and reciprocity give
\begin{equation}\label{CL:eq:ind-j}
 \Ind_Q^J\sigma\simeq
 \bigoplus_{\nu\in\widehat T}
   \lambda_\nu^{\oplus b_\nu},
 \qquad b_\nu=\dim\Hom_Q(\sigma,\lambda_\nu|_Q).
\end{equation}
For any irreducible smooth $G$-representation $\Pi$, reciprocity gives
\[
 \Hom_K(\rho_\sigma,\Pi)
 \simeq\Hom_Q(\sigma,\Pi)
 \simeq\Hom_J(\Ind_Q^J\sigma,\Pi).
\]
Each $\lambda_\nu$ is an $\scl_\nu$-type. Hence the inertial classes of irreducible $G$-representations containing $\rho_\sigma$ are exactly the classes indexed by $\mathcal A(\sigma)$. Every indicated class does occur, since $\pi_\nu$ contains $\lambda_\nu$. Pairwise separation proves \eqref{CL:eq:branch-criterion}. All unramified twists are trivial on $K$, so typicality here is the type property.
\end{proof}

We now analyze the Heisenberg restriction to $Q^1$.
The radical characters and multiplicity spaces in this
restriction govern the remaining inertial ambiguity.

The subgroup $\widetilde R$ introduced above lies in
$Q^1$, and $\widetilde R/\ker\theta$ is abelian. The already
defined set $X_R$ is a nonempty torsor for
$R^*=\Hom(R,\mu_p)$ and has $|R|$ elements. Conjugation
by $Q^1$ is trivial on these characters, so the natural
$Q$-action on $X_R$ factors through $Q/Q^1=T$.

\begin{lemma}\label{CL:lem:restriction}
For each $\xi\in X_R$ there is a unique irreducible representation $\eta_\xi$ of $Q^1$ with scalar $\widetilde R$-character $\xi$. One has
\begin{equation}\label{CL:eq:restriction}
 \dim\eta_\xi=\sqrt{|W|/|R|},\qquad
 \eta|_{Q^1}\simeq\bigoplus_{\xi\in X_R}\eta_\xi^{\oplus\delta},
 \qquad \delta=\sqrt{|W^\perp|/|R|}.
\end{equation}
\end{lemma}
\begin{proof}
The algebra of the central-character block of the finite group
$J^1/\ker\theta$ has basis $(u_v)_{v\in\mathsf V}$ with twisted
multiplication and commutation rule
\[
 u_vu_w=\zeta_p^{\,b(v,w)}u_wu_v.
\]
Nondegeneracy makes this algebra a full matrix algebra of
dimension $|\mathsf V|$. Its unique simple module is $\eta$.

The subalgebra with basis indexed by $W$ has center indexed by $R$. Fixing a character $\xi$ of that center gives a full matrix algebra of dimension $|W|/|R|$, because the induced pairing on $W/R$ is nondegenerate. This proves uniqueness and the dimension of $\eta_\xi$.

Conjugation by $J^1$ acts transitively on $X_R$: the pairing map $\mathsf V\to R^*$ is onto. Also $Q^1$ is normal in $J^1$. Consequently all these irreducible constituents occur with the same multiplicity. Comparing dimensions gives
\[
 \sqrt{|\mathsf V|}=|R|\sqrt{|W|/|R|}\,\delta,
\]
which is exactly \eqref{CL:eq:restriction}.
\end{proof}

For $\xi\in X_R$, let $T_\xi$ be its stabilizer and $Q_\xi$ its inverse image in $Q$. The representation $\eta_\xi$ extends to $Q_\xi$, since $Q_\xi/Q^1=T_\xi$ is cyclic. Indeed, choose an intertwiner for a lift of a cyclic generator and rescale it to satisfy the power relation. Fix such an extension $\widetilde\eta_\xi$. The $\eta_\xi$-isotypic subspace of $\kappa$ has the form
\[
 E_\xi\simeq\widetilde\eta_\xi\otimes\mathcal R_\xi,
 \qquad\dim\mathcal R_\xi=\delta,
\]
where $\mathcal R_\xi$ is an ordinary representation of $T_\xi$. Let $S_\xi\subseteq\widehat{T_\xi}$ be its distinct character
support. Another choice of extension $\widetilde\eta_\xi$
differs by a character of $T_\xi$, which translates the
support $S_\xi$, in particular, $|S_\xi|$ is independent
of that choice.

\begin{proposition}\label{CL:prop:ambiguity}
The irreducible $Q$-representations over the $T$-orbit of $\xi$ are
\[
 \sigma_{\xi,\psi}=
 \Ind_{Q_\xi}^{Q}(\widetilde\eta_\xi\otimes\psi),
 \qquad\psi\in\widehat{T_\xi}.
\]
For any such representation,
\begin{equation}\label{CL:eq:ambiguity-size}
 |\mathcal A(\sigma_{\xi,\psi})|
 =[T:T_\xi]\,|S_\xi|.
\end{equation}
Thus only $T$-fixed radical characters can yield typical constituents. For a $T$-fixed radical character $\xi$, typicality is
equivalent to the action of $T$ on $\mathcal R_\xi$ being
scalar.
\end{proposition}
\begin{proof}
The distinct $Q$-conjugates of $\eta_\xi$ are indexed by
$T/T_\xi$, and its extensions to $Q_\xi$ differ by characters
of the cyclic group $T_\xi$. The induced representations
$\sigma_{\xi,\psi}$ are therefore irreducible, pairwise
nonisomorphic, and exhaust all irreducible $Q$-representations
lying above this orbit, by Clifford theory (see
\cite[Theorem~6.11]{Isaacs}). Applying Lemma~\ref{CL:lem:restriction} to the $T$-orbits gives
\[
 \kappa|_Q\simeq
 \bigoplus_{\xi\in X_R/T}
 \Ind_{Q_\xi}^Q(\widetilde\eta_\xi\otimes\mathcal R_\xi).
\]
Write $\mathcal R_\xi=\bigoplus_{\nu\in S_\xi}m_\nu\nu$. Twisting by $\mu$ shows that $\sigma_{\xi,\psi}$ occurs in $\lambda_\mu|_Q$ exactly when
\[
 \psi(\mu|_{T_\xi})^{-1}\in S_\xi.
\]
The restriction map $\widehat T\to\widehat{T_\xi}$ is onto, with kernel of size $[T:T_\xi]$. Different $\nu$ give disjoint fibers. This proves \eqref{CL:eq:ambiguity-size}, Proposition~\ref{CL:prop:branch} gives the typicality assertions.
\end{proof}

We next analyze fixed directions in the stable geometry.

Let $E/F$ be the maximal unramified subextension of $L/F$, put
$B=C_A(E)$ and $\A_B=\A\cap B$, and let
$T_{\mathrm{res}}=\mu_{|k_L|-1}(E)$ represent $T$. The algebra $F[T_{\mathrm{res}}]$ is $E$.
The extension $L/E$ is a totally ramified maximal field in $B$,
so $\A_B$ is the Iwahori order of its chain alcove $C_B$.
The stable-coordinate theorem identifies all stable positions
with points of $C_B$ through the centralizer-building map
\cite[Theorem 5.2]{Skod}. This map is injective and
$B^\times$-equivariant. Since $\A_B^\times$ fixes $C_B$
pointwise, it fixes every vertex in $\mathscr V_L$.
Equivalently, in the simultaneous block coordinates its
lower blocks have nonnegative valuation and its strictly upper
blocks have valuation at least $g=\gcd(f(L/F),d)$, these
preserve all exponent vectors
$g\ge n_0\ge\cdots\ge n_{m-1}=0$.

\begin{lemma}
\label{CL:lem:fixed-directions}
If $y\in\mathscr V_L$ and $H\subseteq K_y$, then
\begin{equation}\label{CL:eq:fixed-directions}
 \mathsf V^T\subseteq W_y,\qquad R_y^T=0,\qquad S_y^T=0.
\end{equation}
In particular the torsor $X_{R_y}$ has exactly one $T$-fixed
character.
\end{lemma}
\begin{proof}
Coprime fixed-coset lifting gives a surjection
\[
 C_{J^1}(T_{\mathrm{res}})\longrightarrow (J^1/H)^{T_{\mathrm{res}}}=\mathsf V^T.
\]
Here is the lifting argument. For a fixed coset $xH$,
$T_{\mathrm{res}}$ and $x^{-1}T_{\mathrm{res}}x$ are complements to the pro-$p$ group
$H$ in $HT_{\mathrm{res}}$. Schur--Zassenhaus in finite quotients,
followed by compactness, conjugates these complements by
an element of $H$. It therefore changes $x$ within $xH$
to an element centralizing $T_{\mathrm{res}}$.

Since $F[T_{\mathrm{res}}]=E$, the centralizer on the left is
$J^1\cap B^\times$. The containment $J^1\subseteq\A^\times$
puts it in $\A_B^\times$, which fixes every stable vertex.
Thus every fixed class has a representative in $Q_y^1$,
proving $\mathsf V^T\subseteq W_y$.

The restriction of the symplectic form to $\mathsf V^T$ is
nondegenerate. Indeed, for $v\in \mathsf V^T$ and arbitrary $u\in \mathsf V$,
invariance gives
\[
 b(v,u)=b\left(v,\frac{1}{|T|}\sum_{t\in T}tu\right).
\]
Consequently a fixed vector orthogonal to $\mathsf V^T$ is zero.
Every fixed vector in $W_y^\perp$ is orthogonal to
$\mathsf V^T\subseteq W_y$, so $(W_y^\perp)^T=0$.
This implies $R_y^T=0$. Taking invariants is exact because
$|T|$ is prime to $p$, so also
$(W_y^\perp/R_y)^T=0$. Finally, the radical-character torsor $X_{R_y}$ is affine
under $R_y^*$. Since $|T|$ is prime to $p$, affine averaging
produces a fixed point, the fixed-point set then has
cardinality $|(R_y^*)^T|=|R_y^T|=1$.
\end{proof}

Thus, at a stable vertex, all $T$-fixed directions of
$\mathsf V$ lie in $W_y$, and the radical-character torsor
$X_{R_y}$ has a unique $T$-fixed element.

\begin{proposition}
\label{CL:cor:coisotropic}\label{CL:thm:main}
At every $\OO_L$-stable vertex $y$ with $H\subseteq K_y$, put
$Q_y=J\cap K_y$ and $W_y=(J^1\cap K_y)/H$. Then
\begin{equation}\label{CL:eq:fixedfree}
\Ind_{Q_y}^{K_y}(\lambda_\mu|_{Q_y})
\text{ contains a typical constituent}
\quad\Longleftrightarrow\quad W_y^\perp\subseteq W_y.
\end{equation}
When the condition holds, the $\scl_\mu$-typical constituent
is unique and occurs with multiplicity one. It has the form
$\rho_y=\Ind_{Q_y}^{K_y}\sigma_y$ with
$\Ind_{Q_y}^{J}\sigma_y\simeq\lambda_\mu$.
\end{proposition}
\begin{proof}
By Proposition~\ref{CL:prop:branch}, typicality is equivalent
to an inducing $Q_y$-constituent having a singleton ambiguity
set. The Clifford branching formula
\eqref{CL:eq:ambiguity-size} shows that this can only occur
for a $T$-fixed radical character whose multiplicity space
has scalar $T$-action.
Lemma~\ref{CL:lem:fixed-directions} gives
$R_y^T=S_y^T=0$ and exactly one $T$-fixed radical
character $\xi_0$.

Let $\mathscr A_\theta$ be the twisted group algebra of
$\mathsf V$ in the central-character block determined by
$\theta$, with basis $(u_v)_{v\in\mathsf V}$, and let
$\mathscr A_W$ be the subalgebra spanned by $u_w$ for
$w\in W_y$. The commutation relation gives
\[
 C_{\mathscr A_\theta}(\mathscr A_W)
   =\bigoplus_{v\in W_y^\perp}\mathbb C u_v.
\]
Moreover, $\mathscr A_{R_y}$ is the center of $\mathscr A_W$.
Let $e_{\xi_0}\in\mathscr A_{R_y}$ be the central idempotent
corresponding to the unique $T$-fixed radical character
$\xi_0$. It selects the $\xi_0$-isotypic block. For $v\in W_y^\perp$, the element $u_v$ commutes with
$\mathscr A_{R_y}$, hence with $e_{\xi_0}$; since $u_v$ is
invertible, $e_{\xi_0}u_ve_{\xi_0}=e_{\xi_0}u_v\ne0$.
If $r\in R_y$, then $u_r$ acts by a scalar on this block, so
\[
 \mathbb C e_{\xi_0}u_{v+r}e_{\xi_0}
   =\mathbb C e_{\xi_0}u_ve_{\xi_0}.
\]
Different cosets in $W_y^\perp/R_y$ give linearly independent
lines: in the original basis $(u_v)$, their supports lie in
disjoint cosets of $R_y$. Consequently
\[
 \End_{\mathbb C}(\mathcal R_{\xi_0})
 \simeq e_{\xi_0}C_{\mathscr A_\theta}(\mathscr A_W)e_{\xi_0}
 =\bigoplus_{\bar v\in S_y}
       \mathbb C e_{\xi_0}u_ve_{\xi_0}.
\]
Conjugation by $T$ fixes $e_{\xi_0}$ and permutes these
one-dimensional operator lines according to its action on
$S_y$. If the $T$-action on the multiplicity space
$\mathcal R_{\xi_0}$ were scalar, its conjugation action on
the endomorphism algebra would be trivial. It would therefore
fix every operator line. The distinctness of the lines would
force every element of $S_y$ to be $T$-fixed. Since
$S_y^T=0$ by Lemma~\ref{CL:lem:fixed-directions}, this gives
$S_y=0$.
Conversely, when $S_y=0$, the multiplicity
$\delta=|S_y|^{1/2}$ is one, so its $T$-action is scalar.
Thus the unique fixed radical character produces precisely
one typical constituent exactly when $S_y=0$, which is
$W_y^\perp\subseteq W_y$.
Heisenberg restriction (Lemma~\ref{CL:lem:restriction})
gives multiplicity one, the branching criterion gives
irreducibility and the type property, and
\eqref{CL:eq:ind-j} gives
$\Ind_{Q_y}^{J}\sigma_y\simeq\lambda_\mu$.
\end{proof}

When a stable $W_y$ is not coisotropic, the finite branching
criterion also gives a quantitative refinement. Keep $H^1\subseteq K_y$, put
$T=J/J^1$, $R=W_y\cap W_y^\perp$, and
$S=W_y^\perp/R$. Let $\xi_0$ be the unique $T$-fixed
radical character and let $\mathcal R_{\xi_0}$ be the
multiplicity representation in its Heisenberg isotypic block.
\begin{proposition}\label{CL:prop:quantitative-ambiguity}
As complex $T$-representations one has
\begin{equation}\label{CL:eq:quantitative-ambiguity}
 \End_{\mathbb C}(\mathcal R_{\xi_0})\simeq\mathbb C[S].
\end{equation}
If $\mathcal R_{\xi_0}=\bigoplus_{\chi\in\widehat T}
a_\chi\chi$, then, for $\omega\in\widehat T$,
\[
 \sum_{\chi}a_\chi a_{\chi\omega}
 =\frac{1}{|T|}\sum_{t\in T}|S^t|\omega(t).
\]
In particular, if $c$ is the number of characters in the
support of $\mathcal R_{\xi_0}$, then
\[
 c\ge\left\lceil\frac{|S|}{\#(T\backslash S)}\right\rceil.
\]
Every irreducible $K_y$-constituent arising from the
$T$-fixed radical character $\xi_0$ has exactly $c$ possible
inertial labels among the classes $\scl_\mu$.
\end{proposition}
\begin{proof}
By the operator-line calculation in the proof of
Proposition~\ref{CL:cor:coisotropic}, the endomorphism algebra
of the $\xi_0$-multiplicity space has one-dimensional lines
indexed by $S=W_y^\perp/R_y$, and $T$ permutes these lines.
We now check that the stabilizer of each line acts trivially
on it. More precisely, let $s\in S$ be fixed by $t\in T$
and choose a lift $x\in J^1$ of $s$. With $t$ represented by
its Teichmuller lift, $txt^{-1}x^{-1}\in\widetilde R$, and
the eigenvalue on the corresponding operator line is
\[
 \alpha=\xi_0(txt^{-1}x^{-1}).
\]
Since $\widetilde R$ is pro-$p$, $\alpha$ has $p$-power
order. But $t$ has order prime to $p$, so its eigenvalue on
a fixed line also has order prime to $p$. Hence $\alpha=1$.
Thus the action on these lines is an honest permutation
action, and we may choose a compatible basis orbit by orbit. Consequently
$\operatorname{tr}(t\mid\End\mathcal R_{\xi_0})=|S^t|$,
which proves \eqref{CL:eq:quantitative-ambiguity}, including
when $p=2$. Character orthogonality gives the displayed
correlation formula. Evaluating at $\omega=1$ gives
$\sum_\chi a_\chi^2=\#(T\backslash S)$ while
$\sum_\chi a_\chi=\sqrt{|S|}$. Since exactly $c$ of the coefficients $a_\chi$ are nonzero,
we have
\[
 |S|=\left(\sum_\chi a_\chi\right)^2
 \le c\sum_\chi a_\chi^2
 =c\,\#(T\backslash S),
\]
by the Cauchy--Schwarz inequality. This proves the asserted
lower bound for $c$. The finite Clifford branching formula
\eqref{CL:eq:ambiguity-size} identifies this character
support with the set of inertial labels.
\end{proof}

\subsection{Distinguishing stable orbits}\label{CL:sec:stable}

With the vertex coisotropy criterion in hand, we next prove that distinct
$L^\times$-orbits of stable vertices give distinct archetypes.
The key point is a no-fusion property: an element of $J$ cannot
move one stable vertex to another. This yields the injectivity
of the stable-orbit parametrization.

We keep the same embedded field, simple character, and compact type. Let $\mathscr V_L$ be the set of $\OO_L$-stable vertices. We use the simultaneous lattice coordinates established in Section~\ref{HD:sbg:section}: all vertices of $\mathscr V_L$ lie in one apartment, and a $D$-basis splitting that apartment also splits the $L$-pure hereditary order $\A$. After expanding the residue blocks, its diagonal lattices are
\[
 \Lambda(n)=\bigoplus_{i=1}^N e_i\varpi_D^{n_i}\OO_D.
\]
The vectors $n$ describing stable lattices satisfy the inequalities of that coordinate theorem. Their simultaneous diagonality will distinguish stable vertices under the action of $J$ below.

\begin{lemma}\label{CL:lem:no-fusion}
If $y,z\in\mathscr V_L$ and $j\in J$ satisfies $jy=z$, then $y=z$. Consequently, if $b\in\bJ$ takes $y$ to $z$, it can be written $b=\ell j$ with $\ell\in L^\times$, $j\in Q_y=J\cap K_y$, and $z=\ell y$.
\end{lemma}
\begin{proof}
First suppose $v\in U_\A^1$ takes two diagonal lattice vertices to one another. Change the homothety representative of the second lattice so that
\[
 v\Lambda(n)=\Lambda(n').
\]
Every diagonal entry $v_{ii}$ is a unit of $\OO_D$: the diagonal entries of $\rad(\A)$ lie in $\mathfrak p_D$. Inclusion in the displayed lattice equality gives $n_i\ge n'_i$ for every $i$. On the other hand $v$ has reduced-norm valuation zero, so
\[
 \sum_i n_i=\sum_i n'_i.
\]
Indeed, conjugating the lattice equality by the corresponding diagonal matrices gives an element of $\GL_N(\OO_D)$, and $v_F(\Nrd_D(\varpi_D))=1$. Thus $n_i=n'_i$ for all $i$.

Write $j=tu$ with $t\in\OO_L^\times$ and $u\in J^1\subseteq U_\A^1$. Since $t$ fixes every stable vertex, $uy=t^{-1}z=z$. The first paragraph gives $y=z$. For $b=\ell j$, the vertex $\ell^{-1}z$ is stable, so the first assertion applied to $jy=\ell^{-1}z$ gives $jy=y$ and $z=\ell y$. A compact element fixing a lattice homothety class preserves the lattice itself, because its reduced-norm valuation is zero. Hence $j\in K_y$, proving the final assertion.
\end{proof}

\begin{proposition}\label{CL:prop:conjugacy}
Let $y,z\in\mathscr V_L$ satisfy $H\subseteq K_y\cap K_z$. Let $\sigma_y\in\Irr(Q_y\mid\theta)$ and $\sigma_z\in\Irr(Q_z\mid\theta)$, and set
\[
 \rho_y=\Ind_{Q_y}^{K_y}\sigma_y,\qquad
 \rho_z=\Ind_{Q_z}^{K_z}\sigma_z.
\]
Then
\begin{equation}\label{CL:eq:conjugacy}
 (K_y,\rho_y)\sim_G(K_z,\rho_z)
 \quad\Longleftrightarrow\quad
 \exists\ell\in L^\times:\ \ell y=z,
 \quad{}^\ell\sigma_y\simeq\sigma_z.
\end{equation}
In particular, different $L^\times$-orbits of these stable positions cannot yield the same archetype.
\end{proposition}
\begin{proof}
The induced representations are irreducible by Proposition~\ref{CL:prop:branch}. Suppose $g$ conjugates the two pairs. Since a maximal compact subgroup determines its vertex, $gy=z$. Comparing the two compact inductions in $K_z$ and applying Mackey reciprocity gives $k\in K_z$, with $b=kg$, such that
\[
 \Hom_{Q_z\cap{}^bQ_y}(\sigma_z,{}^b\sigma_y)\ne0.
\]
Since $H\subseteq Q_z$ and ${}^bH\subseteq{}^bQ_y$, restriction to $H\cap{}^bH$ gives
\[
 \Hom_{H\cap{}^bH}(\theta,{}^b\theta)\ne0.
\]
Indeed, $\sigma_z|_H$ is $\theta$-isotypic and
${}^b\sigma_y|_{{}^bH}$ is ${}^b\theta$-isotypic. Thus
$b\in I_G(\theta)=\bJ$.

We have $by=kgy=z$. The group $\bJ$ normalizes $J$ and $H$, so $bQ_yb^{-1}=Q_z$. The mixed intertwining is therefore an isomorphism $\sigma_z\simeq{}^b\sigma_y$ on the whole of $Q_z$. We may therefore write $b=\ell j$, where $\ell\in L^\times$
and $j\in Q_y$, with $\ell y=z$ (see
Lemma~\ref{CL:lem:no-fusion}). Inner conjugation by $j$ preserves the isomorphism class of $\sigma_y$, giving the right side of \eqref{CL:eq:conjugacy}. The converse follows by conjugating the inducing pair by $\ell$.
\end{proof}

\begin{definition}\label{def:stable-archetypes}
Fix $\pi=\pi_\mu$ and the simple character $\theta$.
Let $\Ar_{\theta,\mathrm{st}}(\pi)$ denote the subset of
$\Ar(\pi)$ consisting of classes having a representative
$(K_y,\rho)$ with
\[
 y\in\mathscr V_L,\qquad H\subseteq K_y,\qquad
 \Hom_H(\theta,\rho)\ne0.
\]
\end{definition}
This subset depends on the fixed simple-character datum. Put
\[
 \mathscr Y_\theta=
 \{y\in\mathscr V_L:H\subseteq K_y,\ W_y^\perp\subseteq W_y\}.
\]
For each $y\in\mathscr Y_\theta$, let $\rho_y$ be the unique
typical constituent supplied by Proposition~\ref{CL:cor:coisotropic}.
Conjugation by $L^\times$ preserves this set and transports
$\rho_y$ to $\rho_{\ell y}$.

\begin{proposition}\label{CL:thm:stable-classification}
There is a bijection and an inclusion
\begin{equation}\label{CL:eq:coiso-bijection}
 L^\times\backslash\mathscr Y_\theta
 \ \xrightarrow{\ \sim\ }\ \Ar_{\theta,\mathrm{st}}(\pi)
 \ \subseteq\ \Ar(\pi).
\end{equation}
It sends $L^\times y$ to $[K_y,\rho_y]_G$.
\end{proposition}
\begin{proof}
The extension $\Lambda_\mu$ makes the construction equivariant
under $L^\times$, and uniqueness makes every field stabilizer
preserve the constituent. Proposition~\ref{CL:prop:conjugacy}
proves injectivity. Conversely, an irreducible $K_y$-representation
containing $\theta$ has the form $\Ind_{Q_y}^{K_y}\sigma$
by Proposition~\ref{CL:prop:branch}. If it is a type for $\pi$,
that proposition makes its ambiguity set $\{\mu\}$.
Proposition~\ref{CL:cor:coisotropic} then places $y$ in
$\mathscr Y_\theta$ and identifies this representation with
$\rho_y$. This proves surjectivity onto the stated subset.
\end{proof}

The coisotropic condition can also be expressed in terms of
the rank of the restricted pairing. Define
\begin{equation}\label{CL:eq:rank-defect}
 \varepsilon_y=\dim_{\Fp}\mathsf V
 -2\dim_{\Fp}W_y
 +\operatorname{rank}_{\Fp}(b|_{W_y}).
\end{equation}
Since $R_y=W_y\cap W_y^\perp$, we have
\[
 \varepsilon_y=\dim_{\Fp}(W_y^\perp/R_y).
\]
Consequently, $W_y$ is coisotropic if and only if
$\varepsilon_y=0$.

\subsection{Exhaustion of archetypes}\label{CL:sec:exhaustion}

We now prove that the stable-vertex construction accounts for
every archetype. Character twists show that a Mackey component
containing a typical constituent must have $J\cap K_y$ surject
onto $J/U$ and $H^1\cap K_y$ surject onto $H^1/H^h$. A
centralizer-building argument then reduces such a component, up
to $U$-conjugacy, to one supported at a stable vertex. Combined
with the vertex coisotropy criterion of Section~\ref{CL:sec:heisenberg-local}
and the orbit separation of Section~\ref{CL:sec:stable}, this
proves exhaustion and surjectivity in
Theorem~\ref{CL:thm:general-full-classification}.

We retain the maximal-parameter-field setting and recall the
depth parameters and filtration groups needed for the exhaustion
argument:
\[
 q=-k_0(\beta,\A)>0,\quad s=\lceil q/2\rceil,\quad
 h=\lfloor q/2\rfloor+1,\quad
 U=J^s(\beta,\A)
\]
and let $t=v_\A(\tau_L)>0$, where $\tau_L$ is a uniformizer
of $L$. The realization formula for the simple pair gives the
positive integer
\begin{equation}\label{CL:eq:q0-definition}
 q_0=-k_F(\beta)=q/t\in\mathbf Z_{>0}.
\end{equation}
Put
$B=C_A(E)$, $\A_B=\A\cap B$ and $\PP_B=\rad(\A_B)$,
where $E/F$ is the maximal unramified subextension of $L/F$.
We collect the following filtration and intertwining identities,
which will be used to control the two quotient groups appearing in
the exhaustion argument:
\begin{equation}\label{CL:eq:general-half-data}
 \begin{gathered}
 J=\OO_L^\times U,\qquad J^1=U_L^1U,\qquad
 H^1=U_L^1H^h,\quad H^h\subseteq U,\\
 U\subseteq U_\A^s,\qquad H^h\subseteq U_\A^h,\qquad
 I_G(\theta|_{H^h})=\bJ=L^\times U.
 \end{gathered}
\end{equation}
These are the maximal-parameter-field specializations of
\cite[Propositions~2.25, 3.42 and 3.43, and Theorem~3.50]{Secherre}.
By the defining filtration \(H^h=H^1\cap U_\A^h\) and
\(v_\A(\tau_L)=t\), one has
\[
 U_L^1\cap H^h=U_L^{\lceil h/t\rceil},\qquad
 H^1/H^h\simeq U_L^1/U_L^{\lceil h/t\rceil}.
\]
Thus for \(q_0=2\) the second quotient is
\(U_L^1/U_L^2\), while for \(q_0=1\) it is trivial.
We distinguish the containment and two centralizer conditions:
\begin{equation}\label{CL:eq:general-two-conditions}
\begin{aligned}
\text{(H)}\quad&H^1\subseteq K_y \quad(y\in\VV_L),\\
\text{(B)}\quad&U\cap B^\times\subseteq1+\PP_B^2,\\
\text{(D)}\quad&H^h\cap B^\times\subseteq1+\PP_B^2.
\end{aligned}
\end{equation}
Here (H) is the containment hypothesis from the Introduction,
while (B) and (D) are centralizer-filtration conditions. Since
$H^h\subseteq U$, condition (B) implies (D). The stable-reduction
argument below needs only the weaker condition (D).

Let $p_J:J\to J/U$ and $p_H:H^1\to H^1/H^h$ be the
quotient maps, and for a vertex $y$ put
$Q_y=J\cap K_y$ and $M_y=\Ind_{Q_y}^{K_y}(\lambda|_{Q_y})$.
Both finite quotients are abelian: the first is a quotient of
$\OO_L^\times$, the second of $U_L^1$. They detect different
sources of atypicality: the first through residual-character
twists, and the second through twists of the simple character
that are trivial on $H^h$.
\begin{lemma}\label{CL:lem:quotient-exclusion}
If $M_y$ contains a typical constituent for $[G,\pi]_G$, then
\begin{equation}\label{CL:eq:two-full-images}
 p_J(J\cap K_y)=J/U,\qquad
 p_H(H^1\cap K_y)=H^1/H^h.
\end{equation}
\end{lemma}
\begin{proof}
If the first image is proper, choose a nontrivial character of
$(J/U)/p_J(Q_y)$, inflate it to $J$ and then extend it to
$\bJ=L^\times U$. It is trivial on $Q_y$ but nontrivial on
$\OO_L^\times$. The extension exists by extending the
character on the field-unit quotient and assigning a value to
a uniformizer of $L$. By Lemma~\ref{HD:lem:twist},
the component $M_y$ occurs in both $\pi|_{K_y}$ and
$\pi_\xi|_{K_y}$. As $\pi$ and $\pi_\xi$ are inertially
inequivalent, every irreducible constituent of $M_y$ is atypical.

If the second image is proper, choose a nontrivial character
$\chi$ of $(H^1/H^h)/p_H(H^1\cap K_y)$ and put
$\theta'=\theta\chi$. The two characters agree on $H^h$,
so a mixed intertwiner must lie in
$I_G(\theta|_{H^h})=\bJ$. This group normalizes $H^1$
and fixes $\theta$ under conjugation. A mixed intertwiner in
$\bJ$ would therefore force $\theta'=\theta$, contradicting
$\chi\ne1$. Hence $I_G(\theta',\theta)=\varnothing$.
Since the characters agree on $H^1\cap K_y$,
Lemma~\ref{HD:lem:q1-character-exclusion} makes every
constituent of $M_y$ atypical.
\end{proof}

Write $T_{\mathrm{res}}=\mu_{|k_E|-1}(E)$ and let
\begin{equation}\label{CL:eq:exhaustion-quotient}
 \mathscr Z=\{y:\ p_J(J\cap K_y)=J/U,\ 
                         p_H(H^1\cap K_y)=H^1/H^h\}.
\end{equation}
\begin{proposition}\label{CL:prop:stable-reduction}
Assume (D). Then
\begin{equation}\label{CL:eq:two-quotient-saturation}
 \mathscr Z=U\VV_L.
\end{equation}
Every $U$-orbit in $\mathscr Z$ contains exactly one stable vertex.
Every original component containing a typical constituent can be
transported by an element of $U$ to a stable original component.
\end{proposition}
\begin{proof}
Let $y\in\mathscr Z$.
The group $T_{\mathrm{res}}$ has order $|k_E|-1$, prime to $p$, and
$T_{\mathrm{res}}\cap U=1$ because $U$ is pro-$p$. By the first full-image
condition, $S=(T_{\mathrm{res}}U)\cap K_y$ maps surjectively onto
$T_{\mathrm{res}}\simeq T_{\mathrm{res}}U/U$. Thus there is an exact sequence
\[
 1\longrightarrow U\cap K_y\longrightarrow S
      \longrightarrow T_{\mathrm{res}}\longrightarrow1.
\]
The exact sequence therefore splits by the profinite version
of the Schur--Zassenhaus theorem (see
\cite[Theorem~2.3.15]{RibesZalesskii}). Let
$T_{\mathrm{res}}'\subseteq S$ be a complement to $U\cap K_y$.
The complements $T_{\mathrm{res}}'$ and $T_{\mathrm{res}}$ of $U$ in $T_{\mathrm{res}}U$ are conjugate
by some $c\in U$. For $z=cy$ we therefore have
$T_{\mathrm{res}}\subseteq K_z$, and both full-image conditions are
preserved by this conjugation.

Set $P=H^1\cap K_z$ and $P_0=H^h\cap K_z$.
These are $T_{\mathrm{res}}$-stable pro-$p$ groups with
$P_0\triangleleft P$, and the second surjectivity identifies
$P/P_0$ with $H^1/H^h$. Since $T_{\mathrm{res}}\subseteq E^\times\subseteq
L^\times$ centralizes $U_L^1$, and $H^1=U_L^1H^h$ with
$H^h$ normalized by $T_{\mathrm{res}}$, the action of $T_{\mathrm{res}}$ on $H^1/H^h$
(and hence on $P/P_0$) is trivial.
To spell out fixed-coset lifting, take $x\in P$. The subgroups
$T_{\mathrm{res}}$ and $x^{-1}T_{\mathrm{res}}x$ are complements to $P_0$ in $P_0T_{\mathrm{res}}$,
because $xP_0$ is $T_{\mathrm{res}}$-fixed. By profinite
Schur--Zassenhaus they are conjugate by an element
$u_0\in P_0$. Consequently $xu_0$ centralizes $T_{\mathrm{res}}$ and
represents $xP_0$. Hence
\[
 C_P(T_{\mathrm{res}})\longrightarrow P/P_0\simeq H^1/H^h
 \quad\text{surjectively}.
\]
This argument also applies when $p=2$, since $|T_{\mathrm{res}}|$ is
prime to $p$. If $T_{\mathrm{res}}$ is trivial, the lifting assertion
is immediate.
Lift the class of $1+\tau_L$ and write the resulting element as
\[
 v=(1+\tau_L)w,\qquad w\in H^h.
\]
Both $v$ and $1+\tau_L$ centralize $T_{\mathrm{res}}$, so
$w\in C_A(E)^\times=B^\times$. Condition (D) gives
\[
 v\in(1+\tau_L)(1+\PP_B^2).
\]
By the centralizer fixed-point detector,
Lemma~\ref{HD:udg:detector}, the fixed set of such an element,
inside the $E$-centralizer building, is exactly the
$L/E$-stable alcove. Because $T_{\mathrm{res}}\subseteq K_z$ and the
Teichmuller units generate $\OO_E$, the vertex $z$ is
$E^\times$-fixed in the reduced building. The equivariant
centralizer-building map therefore sends $z$ into this alcove,
so $z$ is $\OO_L$-stable.
This proves $\mathscr Z\subseteq U\VV_L$.
Conversely a stable vertex contains $\OO_L^\times$ and
$U_L^1$ in its stabilizer, so both images are full,
conjugating by $U$ preserves them. Thus equality holds.
If the uniform containment hypothesis (H) also holds, then
$H\subseteq K_z$ at the stable vertex obtained by this
reduction, and the vertex coisotropy criterion applies there
to determine typicality.

Each $U$-orbit contains at most one stable vertex,
by Lemma~\ref{CL:lem:no-fusion}. Conjugation by
$c\in U$ also identifies the original Mackey components using
the inner intertwiner $\lambda(c)$. Finally,
Lemma~\ref{CL:lem:quotient-exclusion} proves the assertion
about typical support.
\end{proof}

\begin{proposition}\label{CL:prop:centralizer-threshold}
For the maximal-field simple pair one has
\begin{equation}\label{CL:eq:threshold-q0}
\begin{aligned}
 \text{(B)}&\ \Longleftrightarrow\ s>t
                    \ \Longleftrightarrow\ q_0\ge3,\\
 \text{(D)}&\ \Longleftrightarrow\ h>t
                    \ \Longleftrightarrow\ q_0\ge2.
\end{aligned}
\end{equation}
\end{proposition}
\begin{proof}
The exact filtration formula
$\PP^a\cap B=\PP_B^{\lceil a/t\rceil}$
and the half-critical containment formulas give the
forward inclusions when $s>t$ or $h>t$. For the converse, the defining filtrations
$J^s=J\cap U_\A^s$ and $H^h=H^1\cap U_\A^h$,
together with $U_L^1\subseteq H^1\subseteq J$, imply
$1+\tau_L\in U$ whenever $s\le t$, and
$1+\tau_L\in H^h$ whenever $h\le t$. In both cases the element centralizes $E$, but
$\tau_L\in\PP_B\setminus\PP_B^2$, so
$1+\tau_L\notin1+\PP_B^2$.
Thus neither corresponding centralizer condition can hold.
The numerical equivalences follow from $q=tq_0$ and the
definitions of $s$ and $h$.
\end{proof}

\begin{proof}[Proof of Theorem~\ref{CL:thm:general-full-classification}]
Since $q_0\ge2$, Proposition~\ref{CL:prop:centralizer-threshold}
shows that (D) holds. Lemma~\ref{CL:lem:quotient-exclusion} forces any component
containing a typical constituent to lie in $\mathscr Z$.
Proposition~\ref{CL:prop:stable-reduction} transports it by
an element of $U$ to a stable component and gives uniqueness
of the stable representative. By (H),
Proposition~\ref{CL:cor:coisotropic} applies there and identifies
the coisotropic positions with the positions containing exactly
one typical constituent. Conversely all $U$-translates of these
components contain the transported typical constituent.
For surjectivity, take an arbitrary archetype represented by
an irreducible $[G,\pi]_G$-type $(K_x,\rho)$. Since $(K_x,\rho)$ is a $[G,\pi]_G$-type,
$\rho$ occurs in $\pi|_{K_x}$. Mackey decomposition places it in
some relative summand. Conjugating that summand by its
double-coset representative identifies it with an original
component $M_z$ for a (possibly different) vertex $z$.
The quotient-exclusion lemma and stable-reduction proposition
then move this typical constituent to a stable $M_y$.
The vertex coisotropy criterion, now applicable by the
standing assumption (H), forces $W_y^\perp\subseteq W_y$.
The stable-orbit no-fusion result
Proposition~\ref{CL:thm:stable-classification} gives injectivity.
Finally, the assertion that all stable orbits contribute if
and only if every $W_y$ is coisotropic follows directly from
the established bijection.
\end{proof}

We record two points concerning the scope of the preceding
theorem. The vertex coisotropy criterion requires the containment
$H^1\subseteq K_y$ only at the vertex under consideration,
whereas the uniform containment hypothesis (H) ensures its applicability
after stable reduction, whose target vertex is not prescribed
in advance. Moreover, an exterior original Mackey component
need not be atypical, since it may be a $U$-translate of a
contributing stable component.

A particularly transparent case arises when the maximal simple
type is contained in every maximal compact subgroup associated
with an $\OO_L$-stable vertex. This reflects the role of
containment underlying the conjectures of Latham--Nevins,
although those conjectures do not hold in general, as shown in
Section~\ref{R2:sec:endpoint-counterexample}. In this contained
setting, the coisotropic condition is automatic, and the main
theorem gives a complete classification of archetypes by stable
field-orbits when $q_0\ge2$. We record this consequence in the
following corollary.

\begin{corollary}\label{CL:cor:contained-case}
Assume $q_0\ge2$ and the containment condition (C), namely
\[
 J\subseteq K_y\qquad\text{for every }y\in\VV_L.
\]
Then there is a natural bijection
\[
 L^\times\backslash\VV_L\xrightarrow{\ \sim\ }\Ar(\pi),
 \qquad L^\times y\longmapsto
 [K_y,\Ind_J^{K_y}\lambda]_G.
\]
Every displayed induction is irreducible. If $\OO_F[\gamma]=\OO_L$
for an integral generator $\gamma$ with minimal polynomial
$P_\gamma$, the source is also
$\mathcal N_0\backslash\mathcal X_{P_\gamma}(\mathfrak M_0)$
by the integral-orbit dictionary.
\end{corollary}
\begin{proof}
Under (C), $J^1\subseteq K_y$ and hence
$W_y=J^1/H=\mathsf V$, with $W_y^\perp=0$.
The main theorem applies since (C) implies (H).
Moreover $J\cap K_y=J$, so its relative Mackey
component is precisely $\Ind_J^{K_y}\lambda$.
Since $I_G(\lambda)=\bJ$ and $\bJ\cap K_y=J$,
the representation $\Ind_J^{K_y}\lambda$ is irreducible by
the compact Mackey irreducibility criterion. Furthermore,
since $(J,\lambda)$ is a $[G,\pi]_G$-type, so is
$(K_y,\Ind_J^{K_y}\lambda)$, by Frobenius reciprocity. Theorem~\ref{CL:thm:general-full-classification}
gives exhaustion and distinguishes the $L^\times$-orbits.
\end{proof}

\begin{remark}\label{rem:contained-J-versus-J1}
For every $\OO_L$-stable vertex $y$, we have
$\OO_L^\times\subseteq K_y$. Since
$J=\OO_L^\times J^1$ in the maximal-parameter-field
setting, it follows that
\[
 J\subseteq K_y\quad\Longleftrightarrow\quad
 J^1\subseteq K_y.
\]
Thus condition (C) can equivalently be formulated using $J^1$.
\end{remark}

\subsection{Independence of the choice of maximal simple type}
After the classification, we record a canonicity consequence in
the contained case. If two maximal simple type presentations of
the same inertial class both satisfy (C) and $q_0\ge2$, their
stable-orbit parametrizations are canonically identified,
independently of the chosen conjugating element. For an embedded
maximal simple type
$(J,\lambda)$ set
\[
 X(J)=\{y:J\subseteq K_y\},\qquad
 N_G(J,\lambda)=\{g:gJg^{-1}=J,\ {}^g\lambda\simeq\lambda\}.
\]
Let $C_L=\Fix_{\Bld(G)}(\OO_L^\times)$ denote the
stable subcomplex $C$ considered in Sections 2 and 3,
the subscript will distinguish the fields in different type
presentations. Under (C), $J$ fixes $C_L$ pointwise. Since
$J=\OO_L^\times U$ and $I_G(\lambda)=L^\times U$,
\[
 \Fix(J)=C_L,\qquad X(J)=\VV_L,\qquad
 N_G(J,\lambda)=L^\times U,
 \qquad N_G(J,\lambda)\backslash X(J)
       =L^\times\backslash\VV_L.
\]
Here a compact subgroup fixing a reduced vertex lies in its
maximal compact stabilizer, by
Lemma~\ref{HD:lem:hd-precise-normalizer}, and the type
normalizer is the intertwining group because $\lambda$ extends
to $L^\times J$. Since $U\subseteq J$ fixes $C_L$ pointwise, the
action of $N_G(J,\lambda)=L^\times U$ on
$X(J)=\VV_L$ has the same orbits as that of $L^\times$.

\begin{proposition}\label{HD:thm:hd-canonical-type-comparison}
Let two maximal-field type presentations of the same supercuspidal
inertial class both satisfy (C) and $q_0\ge2$.
Then conjugation of the maximal simple types induces a canonical
bijection between their stable field-orbit sets, independent of the
chosen conjugating element. This bijection is compatible with the archetype parametrizations
of Corollary~\ref{CL:cor:contained-case}.
\end{proposition}
\begin{proof}
The conjugacy theorem for maximal simple types
\cite[Theorem~A and Corollary~6.2]{SSVI} gives $g\in G$ with
$gJ_1g^{-1}=J_2$ and ${}^g\lambda_1\simeq\lambda_2$.
As $C_i=\Fix(J_i)$, it carries $C_1$ to $C_2$ and
induces a bijection on their vertices. Moreover,
\[
 gN_G(J_1,\lambda_1)g^{-1}=N_G(J_2,\lambda_2),
\]
so, using the pointwise action of $U_i$ on $C_i$, the
induced map on field-orbit sets is explicitly
\[
 L_1^\times y\longmapsto L_2^\times(gy).
\]
This is well defined without requiring
$gL_1g^{-1}=L_2$. If $h$ is another
such conjugator, then $h^{-1}g\in N_G(J_1,\lambda_1)$,
this normalizer acts trivially on its orbit set, so the
transition is independent of the choice. Since compact induction is compatible with conjugation, the
induced map on field-orbit sets agrees with the archetype
parametrizations of Corollary~\ref{CL:cor:contained-case}. This proves the
assertion and the cocycle property for three presentations.
\end{proof}

For an inertial class $\mathfrak s$, let $\mathcal T(\mathfrak s)$
denote the set of embedded maximal simple $\mathfrak s$-types
$(J,\lambda)$, where $J$ is regarded as a subgroup of $G$
and $\lambda$ is taken up to isomorphism as a representation
of $J$. Set
\[
 \mathscr G(\mathfrak s)=G\backslash
 \{((J,\lambda),y):(J,\lambda)\in\mathcal T(\mathfrak s),
                                  \ J\subseteq K_y\}.
\]
\begin{corollary}\label{HD:cor:hd-inertial-intrinsic-correspondence}
If $\mathfrak s$ admits a maximal-field presentation satisfying
(C) and $q_0\ge2$, there is a canonical bijection
\[
 \mathscr G(\mathfrak s)\xrightarrow{\ \sim\ }\Ar(\mathfrak s),
 \quad [((J,\lambda),y)]_G\longmapsto
           [K_y,\Ind_J^{K_y}\lambda]_G.
\]
\end{corollary}
\begin{proof}
Choose a maximal-field presentation $(J_0,\lambda_0)$
satisfying (C) and $q_0\ge2$, with parameter field $L_0$.
By the conjugacy theorem for maximal simple types
\cite[Theorem~A and Corollary~6.2]{SSVI}, every embedded
maximal simple $\mathfrak s$-type is $G$-conjugate to it.
Consequently,
\[
 \mathscr G(\mathfrak s)\simeq
 N_G(J_0,\lambda_0)\backslash X(J_0)
 =L_0^\times\backslash\VV_{L_0}.
\]
The assignment
$L_0^\times y\longmapsto[K_y,\Ind_{J_0}^{K_y}\lambda_0]_G$
is a bijection onto $\Ar(\mathfrak s)$, by
Corollary~\ref{CL:cor:contained-case}. The correspondence is
canonical, since simultaneous conjugation of the type and
vertex does not change the induced archetype, its compatibility
with other presentations is given by
Proposition~\ref{HD:thm:hd-canonical-type-comparison}.
\end{proof}

\begin{corollary}\label{CL:cor:count-contained}
Under the assumptions of the preceding corollary, choose
a maximal-field type presentation satisfying (C) and $q_0\ge2$,
with parameter field $L$. Write $f=f(L/F)$,
$g=\gcd(f,d)$ and $m=Ng/f$.
Then
\[
 \#\Ar(\mathfrak s)=\frac1m\sum_{r\mid\gcd(m,g)}\varphi(r)
   \binom{(m+g)/r-1}{m/r-1}.
\]
\end{corollary}
\begin{proof}
Combine the contained-case bijection with the cyclic
stable-orbit count of Corollary~\ref{HD:sbg:field-orbits}.
\end{proof}

Recall $h_0=\gcd(m,g)$ from Section~\ref{HD:sbg:section}.
The stable-lattice calculation gives
\begin{equation}\label{CL:eq:general-thresholds}
 \ell_{\mathrm{st}}=\left\lceil\frac{(g-1)(m-1)}{h_0}\right\rceil.
\end{equation}
The main classification theorem requires the uniform containment
condition (H), which involves all $\OO_L$-stable vertices and
may be difficult to verify directly. The stable-lattice
calculations of Section~\ref{HD:sbg:section} provide an explicit
numerical threshold ensuring this containment. Together with
the equivalence between condition (D) and $q_0\ge2$ established
in Proposition~\ref{CL:prop:centralizer-threshold}, this gives
a sufficient criterion for the applicability of the main
classification theorem in terms of the simple-stratum
filtration and the stable-lattice parameters. The following
corollary makes this criterion explicit.
\begin{corollary}\label{CL:cor:critical-certificate}
If $q_0\ge2$ and
$\lfloor q/2\rfloor+1\ge\ell_{\mathrm{st}}$, then (H) and
(D) hold and Theorem~\ref{CL:thm:general-full-classification}
applies.
\end{corollary}
\begin{proof}
The group $H^h$ lies in $U_\A^h$. By
Corollary~\ref{HD:sbg:sharp-threshold}, the inequality
$h\ge\ell_{\mathrm{st}}$ ensures that $U_\A^h$, and hence
$H^h$, fixes every $\OO_L$-stable vertex. The group
$U_L^1$ already fixes those vertices, so
$H^1=U_L^1H^h$ satisfies (H). Proposition~\ref{CL:prop:centralizer-threshold}
gives (D).
\end{proof}

\subsection{Unicity under coprime ramification}

Finally, we prove Theorem~\ref{CL:thm:coprime-unicity} by a
separate geometric argument. The condition
$\gcd(e(L/F),N)=1$ forces the stable-vertex set to consist of a
single vertex, and we show that every archetype is represented
there. Unlike Theorem~\ref{CL:thm:general-full-classification},
this argument requires neither the uniform containment
hypothesis (H) nor the bound $q_0\ge2$.

\begin{proof}[Proof of Theorem~\ref{CL:thm:coprime-unicity}]
Write $e=e(L/F)$ and $f=f(L/F)$, so $ef=Nd$.
Set $g=\gcd(f,d)$ and $m=Ng/f$. The coprimality hypothesis
implies $e\mid d$, writing $d=e d_0$ gives
\[
 f=Nd_0,\qquad g=d_0,\qquad m=1.
\]
Let $E/F$ be the maximal unramified subextension of $L/F$,
and put $B=C_A(E)$. The double-centralizer formula and the
restriction of the local Brauer invariant give
\[
 \deg_E B=Nd/f=e,\qquad \operatorname{ind}_E(B)=d/g=e.
\]
Thus $B$ is a division algebra. Equivalently, the
stable-lattice coordinates of Proposition~\ref{HD:sbg:block-geometry}
have $m=1$ and give a unique stable vertex, while
$r_\A=m/\gcd(m,g)=1$ makes the corresponding hereditary
order maximal. The centralizer-building
correspondence of Broussous--Lemaire~\cite{BroussousLemaire}
identifies the $E^\times$-fixed locus in the reduced building
of $G$ with the one-point building of $B^\times$. Denote this
point by $x$.

The Teichm\"uller group $T_{\mathrm{res}}=\mu_{|k_E|-1}(E)$ generates
$\OO_E$ as an $\OO_F$-algebra, since its reduction contains
a generator of $k_E/k_F$. The group $T_{\mathrm{res}}$ preserves vertex
types, and a $T_{\mathrm{res}}$-fixed vertex has an actual $T_{\mathrm{res}}$-stable lattice
representative. Consequently it is $\OO_E$-stable and hence
$E^\times$-fixed. Thus $\operatorname{Fix}(T_{\mathrm{res}})=\{x\}$.
Any $\OO_L$-stable vertex is $T_{\mathrm{res}}$-fixed, conversely $L^\times$
centralizes $E^\times$, fixes $x$, and the elements of
$\OO_L^\times$ preserve an actual representative lattice at $x$.
They additively generate $\OO_L$. Therefore
$\VV_L=\{x\}$. The barycenter of the facet of every $L$-pure
hereditary order is $L^\times$-fixed, so this facet is the
vertex $x$, and $\A$ is its maximal order. In particular
$J\subseteq K_x$.

If $N=1$, then $G=D^\times$ has just one maximal compact
subgroup $\OO_D^\times$. The subgroup $\OO_D^\times$ is normal in $G$.
The irreducible constituents of $\pi|_{\OO_D^\times}$
form a single $G$-conjugacy class, by Clifford theory. Any irreducible $G$-representation
containing one of these constituents has an isomorphic
$\OO_D^\times$-constituent to a conjugate constituent of
$\pi$, and hence differs from $\pi$ by a character of
$G/\OO_D^\times\simeq\mathbb Z$. Such a character is
unramified, so these constituents are $[G,\pi]_G$-types
and unicity follows. Moreover,
\[
 (L^\times J)\cap K_x=J.
\]
Since $I_G(\lambda)=L^\times J$, the compact Mackey
irreducibility criterion shows that
$\Ind_J^{K_x}\lambda$ is irreducible. Frobenius reciprocity
and the maximal-simple-type property show that it is a
$[G,\pi]_G$-type, hence represents the unique archetype.
We now assume $N\ge2$.

Fix a representative lattice $M$ at $x$ and put
$\overline M=M/M\mathfrak p_D$. The commuting actions of
$\OO_E$ on the left and $\OO_D$ on the right make
$\overline M$ a module over
\[
 k_E\otimes_{k_F}k_D\simeq
       \prod_{i=1}^{g}k_{\operatorname{lcm}(f,d)}.
\]
Every simple module for this algebra has $k_D$-dimension
$f/g=N$. Since $\dim_{k_D}\overline M=N$, the module
$\overline M$ is simple. Therefore $T_{\mathrm{res}}$ has no proper nonzero
invariant right $k_D$-subspace of $\overline M$.

Let $z\ne x$ be any vertex and put $Q_z=J\cap K_z$.
After a homothety shift, a lattice representative $\Gamma$
of $z$ lies in $M$ but not in $M\mathfrak p_D$. Its image
$W$ in $\overline M$ is nonzero and proper, if it were all
of $\overline M$, Nakayama's lemma would give $\Gamma=M$.
Because $Q_z$ preserves both $\Gamma$ and $M$, the
subspace $W$ is $Q_z$-invariant. Since $\A$ is maximal,
$J^1\subseteq1+\operatorname{rad}(\A)$ acts trivially on
$\overline M$. Furthermore reduction identifies
$T_{\mathrm{res}}\simeq J/J^1\simeq k_L^\times$. Hence surjectivity of
$Q_z\to J/J^1$ would make $W$ invariant under $T_{\mathrm{res}}$, a
contradiction. Thus
\[
 \operatorname{im}(Q_z\to J/J^1)\ne J/J^1.
\]

Since $U\subseteq J^1$, the failure of surjectivity
of $Q_z\to J/J^1$ implies that $Q_z\to J/U$ is not
surjective. Consequently, every irreducible constituent of
\[
 M_z=\Ind_{Q_z}^{K_z}(\lambda|_{Q_z})
\]
is atypical for $[G,\pi]_G$, by
Lemma~\ref{CL:lem:quotient-exclusion}. This excludes every exterior
original Mackey component, without using (H) or $q_0\ge2$.

Finally $I_G(\lambda)=\bJ$, and
$\bJ\cap K_x=J$. The representation $\rho_x=\Ind_J^{K_x}\lambda$ is therefore
irreducible by the compact Mackey irreducibility criterion. It is a type
by Frobenius reciprocity and the maximal-simple-type
property of $(J,\lambda)$. For any other archetype,
Mackey decomposition of $\pi$ at its maximal compact
subgroup, followed by conjugation, reduces its typical
constituent to one of the $M_z$. The exterior exclusion
forces $z=x$, where $M_x=\rho_x$. Thus every archetype
is $G$-conjugate to $(K_x,\rho_x)$.
\end{proof}

\section{A counterexample to the Latham--Nevins conjectures}
\label{R2:sec:endpoint-counterexample}

In this section, we apply
Theorem~\ref{CL:thm:general-full-classification} to construct an
explicit counterexample to Conjectures~6.1 and~6.3 in the
version~3 preprint of Latham--Nevins~\cite{LathamNevins}. We consider a tame maximal
parameter field in $\GL_3(D)$, where $D$ has index three, and
verify that the hypotheses of the archetype classification theorem
are satisfied. Theorem~\ref{CL:thm:general-full-classification}
then gives a complete classification of the archetypes of the
resulting supercuspidal representation, yielding exactly four
archetypes. Among them, one is supported at a stable vertex $y$
for which $J\not\subseteq K_y$. We show that this archetype
occurs in the original Mackey component associated with a
cuspidal Yu datum, but cannot arise from any contained conjugate
of the original compact type. Consequently, both Latham--Nevins
conjectures fail.

\subsection{The construction}
We use the enlarged-building formulation of
\cite[Section~6]{LathamNevins}: the stabilizer of an enlarged point
above a reduced vertex $y$ is $K_y$, rather than the full stabilizer
of the reduced vertex. Conjecture~6.3 asserts that a type in the
original component $\Ind_{J\cap K_y}^{K_y}(\lambda|_{J\cap K_y})$
forces $J\subseteq K_y$. Conjecture~6.1 asks that every maximal-compact
type arise by induction from a contained conjugate of the fixed
original compact Yu type.

Let $F$ be a nonarchimedean local field of residual characteristic
$p\ge5$, with uniformizer $\varpi$. Let $E/F$ be unramified of degree
three, write $\sigma$ for its Frobenius, and take the cyclic division
algebra
\[
 D=(E/F,\sigma,\varpi),\qquad
 \Pi^3=\varpi,\qquad \Pi a=\sigma(a)\Pi\quad(a\in E).
\]
Choose a Teichm\"uller unit $u\in\OO_E^\times$ whose residue generates
$k_E/k_F$. In $A=M_3(D)$ define
\[
 \iota(a)=\operatorname{diag}(a,\sigma(a),\sigma^2(a)),\qquad
 \tau=\begin{pmatrix}0&0&u\Pi\\ \Pi&0&0\\0&\Pi&0\end{pmatrix},
 \qquad \beta=\tau^{-2}.
\]
Then $\tau\iota(a)=\iota(a)\tau$ and
$\tau^3=\varpi\iota(u)$. Suppressing $\iota$ in the notation,
\[
 L=E(\tau),\quad \OO_L=\OO_E[\tau],\quad [L:F]=9,\quad
 e(L/F)=f(L/F)=3.
\]
Since $\varpi^2\beta^3=u^{-2}$, whose residue still generates
$k_E/k_F$, and $\tau=\varpi u\beta$, we have $F[\beta]=L$.
Put $G=\GL_3(D)$, $\A=M_3(\OO_D)$, and
$U^j=1+M_3(\pp_D^j)$. The element $\tau$ takes
$\OO_D^3$ to $\OO_D^3\pp_D$, so $L^\times$ normalizes $\A$,
$v_{\A}(\tau)=1$, and $v_{\A}(\beta)=-2$.
The usual minimal-element criterion, applied to
$\overline{\varpi^2\beta^3}=\bar u^{-2}$, shows that
$[\A,2,0,\beta]$ is a minimal maximal-field simple stratum with
\[
 q=2,\qquad t=1,\qquad q_0=2.
\]
The minimal filtration formulas recalled in Section~3.1 give
\[
 J^1=U^1,\qquad H=H^1=U_L^1U^2,\qquad
 J=\OO_L^\times U^1.
\]
Fix a simple character $\theta$ of $H$, an associated maximal simple
type $(J,\lambda)$, and the supercuspidal representation
$\pi=\cInd_{\bJ}^G\Lambda$, where $\bJ=L^\times J$ and
$\Lambda|_J=\lambda$. By Proposition~\ref{HD:hd:half-critical-factorization},
$I_G(\theta)=\bJ\subseteq N_G(J)$.

\subsection{The coisotropic endpoint component}
For $r=(r_0,r_1,r_2)\in\mathbb Z^3$, write
$\Lambda(r)=\bigoplus_{i=0}^2e_i\Pi^{r_i}\OO_D$.
Proposition~\ref{HD:sbg:block-geometry}, expressed in the basis
above, identifies the $\OO_L$-stable vertices with these lattices,
modulo common translation of $r$. Set $r_2=0$. The three
nonzero entries of $\tau$ impose exactly
\[
 r_0-r_1\ge-1,\qquad r_1-r_2\ge-1,\qquad r_0-r_2\le1.
\]
Thus $r_1\ge-1$, $r_0\le1$, and $r_0\ge r_1-1$.
For $r_1=-1,0,1,2$, the number of possible values of $r_0$
is respectively $4,3,2,1$. Hence these inequalities give
exactly $4+3+2+1=10$ stable vertices, exhausting the
stable-coordinate list. Their exponent spreads are at most
two. Hence $U^2$ fixes every stable vertex, as does $U_L^1$,
so $H\subseteq K_z$ for every $z\in\mathscr V_L$.
The group $U^1$ fixes precisely those stable vertices of spread at
most one. The other three, represented by
\[
 (-2,-1,0),\qquad (1,-1,0),\qquad (1,2,0),
\]
form one $L^\times$-orbit under $\tau$ and have
$J\not\subseteq K_z$. Choose
\[
 y=[\Lambda(1,-1,0)],\qquad
 a_y=\operatorname{diag}(\Pi,\Pi^{-1},1),\qquad
 K=K_y=a_y\GL_3(\OO_D)a_y^{-1}.
\]
Indeed, $1+\Pi E_{01}\in J$ but
$a_y^{-1}(1+\Pi E_{01})a_y=1+\Pi^{-1}E_{01}\notin K_0$.

Put $k=k_E=k_D$, $v=\bar u$, and $v_i=\sigma^i(v)$.
Via $1+\Pi A\pmod{U^2}\leftrightarrow\bar A$, the image of
$U_L^1$ in $U^1/U^2\simeq M_3(k)$ is
\[
 R_0=\left\{\begin{pmatrix}
 0&0&\sigma^2(va)\\a&0&0\\0&\sigma(a)&0
 \end{pmatrix}:a\in k\right\}.
\]
At $y$ the only additional first-layer stabilizer condition is
$A_{01}=0$. Thus
\[
 \mathsf V=J^1/H\simeq M_3(k)/R_0,\qquad
 W_y\simeq\{A\in M_3(k):A_{01}=0\}/R_0,
\]
so $\dim_{k_F}\mathsf V=24$ and $\dim_{k_F}W_y=21$.

Take $\psi_F$ trivial on $\pp_F$ and nontrivial on $\OO_F$.
On $U^2$ the minimal simple-character formula is
$\theta(1+X)=\psi_F(\Trd_{A/F}(\beta X))$.
Writing $P$ for the reduction of $\beta\Pi^2$,
\[
 P=\begin{pmatrix}0&0&1\\v_1^{-1}&0&0\\0&v_2^{-1}&0\end{pmatrix},
\]
the commutator pairing on $M_3(k)$, with values in $k_F$, is
\[
 \widetilde b(A,B)=\Tr_{k/k_F}\operatorname{tr}
 \bigl(P(\sigma^2(A)B-\sigma^2(B)A)\bigr).
\]
For $k_F$-linear subspaces its orthogonal complements agree with
those for the $\mathbb F_p$-valued pairing $b_\theta$.
Set $\mathcal D(A)=P\sigma^2(A)-\sigma(A)\sigma(P)$. Then
$\widetilde b(A,B)=\Tr_{k/k_F}\operatorname{tr}(\mathcal D(A)B)$.
For $z\in k$, a direct calculation gives
\[
 \begin{split}
 D(z)&=\operatorname{diag}
 \left(z,\frac{v}{v_1}\sigma(z),\sigma^2(z)\right),\\
 \mathcal D(D(z))&=
 \left(\frac1{v_1}-\frac{v_1}{v_2^2}\right)
 \sigma^2(z)E_{10}.
 \end{split}
\]
Since $B_{01}=0$ for every $B$ representing $W_y$, these
three independent classes $[D(z)]$ lie in $W_y^\perp$ and in $W_y$.
As $\mathsf V$ is symplectic and $W_y$ has codimension three,
$\dim_{k_F}W_y^\perp=3$. Consequently
\[
 W_y^\perp=
 \left\{\left[\operatorname{diag}
 \left(z,\frac{v}{v_1}\sigma(z),\sigma^2(z)\right)\right]:z\in k\right\}
 \subseteq W_y.
\]
By Proposition~\ref{CL:cor:coisotropic}, the original component
$M_y=\Ind_{J\cap K}^{K}(\lambda|_{J\cap K})$ contains a unique
$[G,\pi]_G$-typical irreducible constituent $\rho_y$.

To count the archetypes, the gap vector
\[
 (r_0-r_1+1,\ r_1-r_2+1,\ r_2-r_0+1)
\]
has nonnegative entries summing to three, and $L^\times$ acts by
cyclic rotation. Its four orbits have representatives
$(3,0,0)$, $(2,1,0)$, $(2,0,1)$, and $(1,1,1)$.
The first is the noncontained orbit just considered. At the remaining
seven vertices $J\subseteq K_z$, hence $W_z=\mathsf V$.
All four orbits are therefore coisotropic, and the uniform
containment of $H$, together with $q_0=2$, permits a direct
application of Theorem~\ref{CL:thm:general-full-classification}:
\[
 \#\Ar(\pi)=4.
\]

\subsection{Realization by a cuspidal Yu datum}
Let $T=\operatorname{Res}_{L/F}\mathbb G_m\subset G$.
The extension $L/F$ is tame and $T/Z_G$ is anisotropic.
Let $X_\beta^*\in(\operatorname{Lie}^*(T))^T(F)$ be the invariant linear form
\[
 X_\beta^*(X)=\operatorname{Trd}_{A/F}(\beta X)
             =\operatorname{Tr}_{L/F}(\beta X),
 \qquad X\in\operatorname{Lie}(T)=L.
\]
We verify that $X_\beta^*$ is $G$-generic of depth $2/3$ in the
sense of Mayeux--Yamamoto~\cite[Definitions~3.5--3.11]{MY}.
With $\operatorname{ord}$ normalized by
$\operatorname{ord}(\varpi)=1$, we have
$\operatorname{ord}(\beta)=v_L(\beta)/e(L/F)=-2/3$.
In the toral specialization $E'=L$, $E=F$ of
\cite[Proposition~7.10(1)]{MY}, this gives
$X_\beta^*\in\operatorname{Lie}^*(T)_{\widetilde x,-2/3}$,
which is GE0. Over $\overline F$, the group $G$ is $\GL_9$
and $T$ is the diagonal torus indexed by the nine
$F$-embeddings $\iota_i:L\hookrightarrow\overline F$.
For the root $\alpha_{ij}$ corresponding to distinct embeddings
$\iota_i,\iota_j$, Proposition~7.8 of~\cite{MY} gives
\[
 X_{\beta,\overline F}^*(H_{\alpha_{ij}})
       =\iota_i(\beta)-\iota_j(\beta).
\]
Choose $\varpi^{2/3}\in\overline F$ with
$(\varpi^{2/3})^3=\varpi^2$. The nine elements
$\varpi^{2/3}\iota_i(\beta)$ are units, and their cubes are
the three Frobenius conjugates of $u^{-2}$, each occurring
with its three cube-root choices. Since $\bar u^{-2}$ generates
$k_E/k_F$ and $p\ge5$, these nine residues are pairwise
distinct. Consequently
\[
 \operatorname{ord}(\iota_i(\beta)-\iota_j(\beta))=-2/3
 \qquad(i\ne j),
\]
which is GE1. The absolute root datum of $G$, an inner form
of $\GL_9$, is of type $A_8$, so GE2 follows from
\cite[Corollary~3.9]{MY}. Thus $X_\beta^*$ is $G$-generic
of depth $2/3$.

The character $\phi_0$ constructed below is realized by
$X_\beta^*$ on
$T(F)_{\widetilde x,\,2/3:2/3+}=U_L^2/U_L^3$:
on $U_L^2$ its defining formula reduces to
$\psi_F(\operatorname{Tr}_{L/F}(\beta z))$. It is trivial
on $U_L^3$ and nontrivial on $U_L^2$, as verified below.
Thus any extension $\Phi_0$ of $\phi_0$ to $L^\times$ is
$G$-generic relative to $\widetilde x$ of depth $2/3$.

To match the original compact Yu type, on $U_L^1$
choose
\[
 \phi_0(1+z)=\psi_F\left(\Tr_{L/F}
 \left(\beta\left(z-\frac{z^2}{2}\right)\right)\right),
 \qquad z\in\pp_L.
\]
The quadratic correction makes $\phi_0$ multiplicative:
the product error lies in $\pp_L^3$, whose image under
$\Tr_{L/F}(\beta\,\cdot)$ lies in $\pp_F$.
Moreover $\phi_0$ is trivial on $U_L^3$ and
$\phi_0(1+\tau^2a)=\psi_F(3\Tr_{E/F}(a))$ for $a\in\OO_E$.
Thus it has depth $2/3$. Since $\psi_\beta$ is
$L^\times$-invariant and $\phi_0$ agrees with it on
$U_L^2=U_L^1\cap U^2$, the character
$\theta(\ell h)=\phi_0(\ell)\psi_\beta(h)$, for
$\ell\in U_L^1$ and $h\in U^2$, is a minimal simple character
of $H$ (see \cite[Definition~2.12]{MY}). We choose this $\theta$
in the construction above.

Choose an extension $\Phi_0$ of $\phi_0$ to $L^\times$.
Let $\kappa_{\Phi_0}$ denote the restriction to $J$ of the
Heisenberg--Weil factor $\kappa_0$ in the one-step
Mayeux--Yamamoto Yu construction, with $\Phi_1=1$. By
\cite[Proposition~10.5]{MY}, it extends the Heisenberg
representation $\eta$ of $J^1$. Since $\lambda$ and
$\kappa_{\Phi_0}|_J$ are both extensions of $\eta$ to $J$,
there is a unique character
$\chi\in\widehat{J/J^1}\simeq\widehat{k_L^\times}$ such that
\[
 \lambda\simeq\kappa_{\Phi_0}|_J\otimes\chi.
\]
Choose $\xi\in\widehat{k_L^\times}$ with $\xi\ne\chi$,
inflate it to $\OO_L^\times$, and extend it to $L^\times$
by requiring $\xi(\tau_L)=1$. Put
\[
 \Phi_0^\sharp=\Phi_0\xi,\qquad
 \rho^\sharp|_{\OO_L^\times}=\chi\xi^{-1},
 \qquad \rho^\sharp(\tau_L)=1.
\]
Here $\chi\xi^{-1}$ is inflated through
$\OO_L^\times/U_L^1\simeq k_L^\times$. These conditions
define a character $\rho^\sharp$ of $L^\times$.
It is trivial on $U_L^1$ and nontrivial on $\OO_L^\times$,
because $\chi\xi^{-1}\ne1$. Since $\xi$ is trivial on
$U_L^1$, the character $\Phi_0^\sharp$ agrees with $\Phi_0$
there, in particular on $U_L^2/U_L^3$, and remains
$G$-generic of depth $2/3$.

By Mayeux--Yamamoto
\cite[Lemma~3.16, Definitions~3.17 and 3.19]{MY}, replacing
$\Phi_0$ by $\Phi_0\xi$ tensors the corresponding
Heisenberg--Weil factor on $J$ by $\xi$. Proposition~10.5
shows that this factor still extends $\eta$. The depth-zero
factor $\rho^\sharp$, inflated to $J$ through
$J/J^1\simeq k_L^\times$, is $\chi\xi^{-1}$. Hence the
compact Yu representation restricts to
\[
 (\rho^\sharp\otimes\kappa_{\Phi_0^\sharp})|_J
 \simeq(\chi\xi^{-1})\otimes
       (\kappa_{\Phi_0}|_J\otimes\xi)
 \simeq\lambda.
\]
Here the final factor $\kappa_1$ is trivial because
$r_0=r_1$ and $\Phi_1=1$.

The finite quotient $\OO_L^\times/U_L^1\simeq k_L^\times$
is a torus, so every character of it is cuspidal, as in
Mayeux--Yamamoto~\cite[Proposition~8.5(1)]{MY}. The
nontriviality of $\rho^\sharp|_{\OO_L^\times}$ also gives
the nontriviality required in their Yu-datum condition
\cite[\S~3.3, p.~799]{MY}. Since
$G^0(F)_{[\widetilde x]}=G^0(F)=L^\times$, the compact
induction required in the Yu datum is
$\operatorname{c\!-Ind}_{L^\times}^{L^\times}\rho^\sharp
=\rho^\sharp$, which is irreducible and supercuspidal;
this is the toral specialization of
\cite[Theorem~10.6]{MY}.

Take the toral Yu datum
\[
 \Psi=(\widetilde x,(G^0\subset G^1),(r_0,r_1),
       (\Phi_0^\sharp,\Phi_1),\rho^\sharp),
\]
where $G^0=T$, $G^1=G$, $r_0=r_1=2/3$, and $\Phi_1=1$.
Thus $s_0=r_0/2=1/3$. The point $\widetilde x$ lies above
$[\OO_D^3]$, and the relevant compact subgroups are
\[
 G^0(F)_{\widetilde x}=\OO_L^\times,\qquad
 G^1(F)_{\widetilde x,1/3}=U^1,\quad
 G^1(F)_{\widetilde x,1/3+}=U^2,\qquad
 {}^\circ K^1(\Psi)=J,\quad K_+^1(\Psi)=H.
\]
Since the reduced building of $T$ is a point,
$G^0(F)_{[\widetilde x]}=L^\times$, while
$G^0(F)_{\widetilde x,0+}=U_L^1$. The Yu type on $J$
is precisely the prescribed maximal simple type $(J,\lambda)$.

\subsection{Failure of the two conjectures}
Let $\widetilde y$ be an enlarged point above $y$. Then
$G_{\widetilde y}=K$ and the original relative Mackey component
$\tau(\widetilde y,1)$ of \cite[Section~6]{LathamNevins}
is $M_y$. It contains the type $\rho_y$ although
$J\not\subseteq K$, contradicting Conjecture~6.3.

For Conjecture~6.1, suppose that $\rho_y$ occurs in
$\Ind_{{}^gJ}^{K}({}^g\lambda)$ for some $g\in G$
with ${}^gJ\subseteq K$. By
Proposition~\ref{CL:cor:coisotropic}, write
$\rho_y=\Ind_Q^K\sigma_y$, where $Q=J\cap K$ and
$\sigma_y|_H$ is $\theta$-isotypic. Compact Mackey theory
gives $k\in K$, with $h=kg$, such that
\[
 \Hom_{Q\cap{}^hJ}(\sigma_y,{}^h\lambda)\ne0.
\]
Restriction to $H\cap{}^hH$ shows that $h$ intertwines $\theta$,
so $h\in I_G(\theta)=\bJ\subseteq N_G(J)$. Therefore
$J={}^hJ={}^k({}^gJ)\subseteq K$, a contradiction.
Thus $\rho_y$ cannot arise from any contained conjugate of the
original compact Yu type, contradicting Conjecture~6.1.

\end{document}